\documentclass[a4paper,11pt]{article}
\usepackage[english]{babel}
\usepackage{amssymb,amsmath,amsthm}
\usepackage[margin=22mm,top=21mm,bottom=21mm,headheight=15pt]{geometry}
\usepackage{indentfirst}
\usepackage[numbers,sort&compress]{natbib}
\usepackage[unicode,colorlinks=true,linkcolor=black,citecolor=black,urlcolor=black]{hyperref}
\usepackage{bookmark}
\hypersetup{pdftitle={The Erd\H{o}s--Frankl conjecture on multiple intersections in the Boolean cube},
 pdfauthor={Yulai Ma},pdfsubject={Extremal set theory}}

\allowdisplaybreaks[4]
\newtheorem{thm}{Theorem}[section]
\newtheorem{lem}[thm]{Lemma}

\numberwithin{equation}{section}
\renewcommand\ge\geqslant
\renewcommand\geq\geqslant
\renewcommand\le\leqslant
\renewcommand\leq\leqslant

\newcommand{\D}{\mathcal D}\newcommand{\PP}{\mathcal P}
\newcommand{\G}{\mathcal G}\newcommand{\R}{\mathcal R}
\newcommand{\A}{\mathcal A}\newcommand{\F}{\mathcal F}
\newcommand{\B}{\mathcal B}\newcommand{\U}{\mathcal U}
\newcommand{\x}{\varepsilon}\newcommand{\E}{\mathbb E}
\title{The Erd\H{o}s--Frankl conjecture on multiple intersections\\ in the Boolean cube}
\author{\small Yulai Ma\\
{\small Center for Combinatorics and LPMC, Nankai University, Tianjin 300071, P.R.\ China}\\
{\small Email: \href{mailto:ylma@nankai.edu.cn}{ylma@nankai.edu.cn}
}}
\date{}

\begin{document}
\maketitle

\begin{abstract}
A family of sets is \(r\)-wise \(t\)-intersecting if any \(r\) of its
members have at least \(t\) elements in common. Let \(M\) be a
\((t+ri)\)-subset of an \(n\)-element set \(X\), where \(i\ge0\) is an
integer. The family of all subsets of \(X\) missing at most \(i\)
elements of \(M\) is \(r\)-wise \(t\)-intersecting. Erd\H{o}s and
Frankl conjectured that for some \(i\) this construction gives a
family of maximum size. In this paper, we prove the conjecture for
all \(r\ge3\) and characterize all extremal families. Moreover, for
fixed \(r\) and \(t\), every nearly extremal family is contained
in a unique extremal family.

In the proof we take complements and project away \(r\) coordinates
at a time. A weighted exchange argument allows us to treat the
Boolean cube and uniform families simultaneously. For families
of \(k\)-sets, we prove the uniform analogue when
\(t\le k\le (r-1)n/r\) and \(2k\le n+t+r-3\). For fixed \(r\) and
\(t\), we extend this result to \(k\le(1/2+\eta)n\) for some
\(\eta=\eta(r,t)>0\). We also show that if \(r\ge180t\), then the
only extremal families are the full \(t\)-stars for all
\(t\le k\le (r-1)n/r\).

\end{abstract}

\section{Introduction}

\noindent Let \([n]=\{1,2,\ldots,n\}\). We denote by \(2^{[n]}\) and
\(\binom{[n]}k\) the families of all subsets and all \(k\)-subsets
of \([n]\), respectively. A family \(\F\subseteq 2^{[n]}\) is
\emph{\(r\)-wise \(t\)-intersecting} if
\[
 |F_1\cap F_2\cap\cdots\cap F_r|\ge t
 \quad\text{for all } F_1,F_2,\ldots,F_r\in\F.
\]
Here we allow repetitions. Note that if \(|\F|\ge r\), it suffices
to consider \(r\) distinct members, since any collection of fewer
than \(r\) distinct members can be extended to one of size \(r\).

How large can an \(r\)-wise \(t\)-intersecting family be? A natural
construction is to fix a \(t\)-subset of \([n]\) and take all sets
containing it. Such a family is called a \emph{full \(t\)-star}.
More generally, let \(i\) be a nonnegative integer with \(t+ri\le n\)
and let \(M\) be a \((t+ri)\)-subset of \([n]\). Put
\[
 \B_i(M)=\{F\subseteq[n]:|M\setminus F|\le i\}.
\]
Clearly, \(\B_0(M)\) is a full \(t\)-star. Since any \(r\) members of
\(\B_i(M)\) together miss at most \(ri\) elements of \(M\), the family
\(\B_i(M)\) is \(r\)-wise \(t\)-intersecting.

Erd\H{o}s and Frankl conjectured that one of the above families is
of maximum size (see Frankl~\cite[p.~73]{F76} and
\cite[Conjecture~6.2]{FW}). For \(r=2\), the maximum was determined
by Katona~\cite{K}. For \(r\ge3\) and \(n\ge t+r\), observe that
\[
 |\B_0([t])|=2^{n-t}\quad\text{and}\quad
 |\B_1([t+r])|=(t+r+1)2^{n-t-r}.
\]
Thus, a necessary condition for a full \(t\)-star to be of maximum
size is \(t\le 2^r-r-1\). Frankl~\cite{F91,F19} showed that this
condition is also sufficient. What happens when
\(t>2^r-r-1\)? Our first result settles the conjecture and
determines all the extremal families.

\begin{thm}\label{cube}
Let \(r\ge3\) and \(n\ge t\ge1\). If \(\F\subseteq2^{[n]}\) is
\(r\)-wise \(t\)-intersecting, then
\[
 |\F|\le
 \max_{0\le i\le\lfloor(n-t)/r\rfloor}
 2^{n-t-ri}\sum_{j=0}^i\binom{t+ri}{j}.
\]
Equality holds if and only if \(\F=\B_i(M)\) for some index \(i\)
attaining the maximum and some \((t+ri)\)-set \(M\subseteq[n]\).
There are at most two such indices, and if there are two, they
are consecutive.
\end{thm}

While completing this paper, we learned that Frankl, Wang, Yang and Zhang~\cite{FWYZ} had proved the conjecture and characterized
all extremal families for \(r\ge5\). Our proof is different and applies to all \(r\ge3\). Moreover,
the same argument also applies to uniform families.

For a \((t+ri)\)-set \(M\subseteq[n]\), let
\[
 \B_i^{(k)}(M)=\B_i(M)\cap\binom{[n]}k.
\]
In particular, \(\B_0^{(k)}(M)\) is a full \(t\)-star in
\(\binom{[n]}k\). Frankl conjectured that if
\(t\le k\le (r-1)n/r\), then one of the families \(\B_i^{(k)}(M)\)
is a largest \(r\)-wise \(t\)-intersecting family of \(k\)-sets
(see \cite[Conjecture~1.1]{FT} and \cite[Conjecture~1.2]{FW25}).
For \(r=2\), this follows from the Complete Intersection Theorem
of Ahlswede and Khachatrian~\cite{AK}. For \(t=1\), Frankl~\cite{F76s}
proved that a full star is of maximum size.

For \(r\ge3\) and \(t\ge2\), several results on this problem were
obtained by Frankl and Tokushige~\cite{FT05}, Tokushige~\cite{T07,T07b,T10}
and Frankl and Wang~\cite{FW25,FW}. In particular,
Tokushige~\cite{T07} determined the maximum in a range
near the middle layer in which it suffices to consider \(i=0,1\).
For \(r=3\), \(t\ge42\) and \(k\ge t+2\), Frankl and
Wang~\cite{FW} determined precisely when a full
\(t\)-star is of maximum size.

In the following theorem we verify Frankl's conjecture for all
\(k\le n/2\) and, in fact, for a somewhat larger range of \(k\).
Here and throughout this paper, we put \(\binom ab=0\) if \(b<0\)
or \(b>a\), and write \(x_+=\max\{x,0\}\).

\begin{thm}\label{main}
Let \(r\ge3\), \(1\le t\le k\le (r-1)n/r\) and \(2k\le n+t+r-3\).
If \(\F\subseteq\binom{[n]}k\) is \(r\)-wise \(t\)-intersecting, then
\begin{equation}\label{uniform-formula}
 |\F|\le
 \max_{0\le i\le\lfloor(k-t)/(r-1)\rfloor}
 \;\sum_{j=0}^{i}\binom{t+ri}{j}\binom{n-t-ri}{k-t-ri+j}.
\end{equation}
Equality holds if and only if \(\F=\B_i^{(k)}(M)\) for some index
\(i\) attaining the maximum and some \((t+ri)\)-set \(M\subseteq[n]\).
Again, at most two indices attain the maximum, and any two such
indices are consecutive.
\end{thm}

To see why the range of \(i\) in \eqref{uniform-formula} is as
stated, note that each member of \(\B_i^{(k)}(M)\) contains at least
\(t+(r-1)i\) elements of \(M\). Thus \(\B_i^{(k)}(M)\) is nonempty
precisely when \(t+(r-1)i\le k\). This inequality and
\(k\le(r-1)n/r\) imply \(t+ri\le n\). The summand corresponding to
\(j\) counts the members missing exactly \(j\) elements of \(M\).

It is worth pointing out that even for \(n=2k\), the maximizing
index in Theorem~\ref{main} can be arbitrarily large. Indeed, for
fixed \(r,t,i\), as \(k\) tends to infinity, we have
\[
 \frac{|\B_i^{(k)}(M)|}{\binom{2k}{k}}\longrightarrow
 q_i=2^{-t-ri}\sum_{j=0}^i\binom{t+ri}{j},
\]
since each prescribed intersection with \(M\) has limiting
probability \(2^{-|M|}\). Now fix \(r\) and a nonnegative integer \(a\).
For each \(0\le i\le a\), we have
\(q_{i+1}/q_i\sim t/(2^r(i+1))\) as \(t\) tends to infinity.
Choosing first \(t\) and then \(k\) sufficiently large, we see that
the family of index \(a+1\) is larger than any of the families
with index at most \(a\).

For which values of \(k\) is a full \(t\)-star of maximum size?
This question was raised separately by Frankl and
Wang~\cite[Conjecture~6.4]{FW}. In the range of Theorem~\ref{main},
it suffices to compare the first two families. More precisely,
if \(t+r\le n\), a full \(t\)-star is of maximum size if and only if
\[
 |\B_1^{(k)}([t+r])|\le\binom{n-t}{k-t}.
\]
This follows from Lemma~\ref{models}, since once the size fails
to increase, it decreases strictly at every subsequent feasible step.

For fixed \(r\) and \(t\), Theorem~\ref{main} allows \(k\) to exceed
\(n/2\) by only a constant. Our next result shows that we can
increase \(k\) by a positive fraction of \(n\).

\begin{thm}\label{band}
For any integers \(r\ge3\) and \(t\ge1\), there exists a constant
\(0<\eta=\eta(r,t)<1/2-1/r\) such that if
\(t\le k\le(1/2+\eta)n\), then the bound in \eqref{uniform-formula}
and the characterization of equality in Theorem~\ref{main} hold.
\end{thm}

When \(r\) is sufficiently large compared with \(t\), we can
determine the maximum for the entire range of \(k\) in Frankl's
conjecture, including the case \(rk=(r-1)n\).

\begin{thm}\label{all}
Let \(r\ge180t\) and \(1\le t\le k\le(r-1)n/r\). If
\(\F\subseteq\binom{[n]}k\) is \(r\)-wise \(t\)-intersecting, then
\[
 |\F|\le\binom{n-t}{k-t},
\]
with equality if and only if \(\F\) is a full \(t\)-star.
\end{thm}

In order to prove Theorem~\ref{band}, we need the following
strengthening of Theorem~\ref{cube}. Let \(m(n,r,t)\) denote the
maximum in Theorem~\ref{cube}. If the size of an \(r\)-wise
\(t\)-intersecting family is close to \(m(n,r,t)\), then it is
contained in an extremal family. Moreover, this extremal family
is unique even when two different indices attain the maximum.

\begin{thm}\label{containment}
For any integers \(r\ge3\) and \(t\ge1\), there exists a constant
\(\rho=\rho(r,t)>0\) such that the following holds for every
\(n\ge t\). If \(\F\subseteq2^{[n]}\) is \(r\)-wise \(t\)-intersecting
and
\[
 |\F|>m(n,r,t)-\rho\,2^n,
\]
then there is a unique extremal family \(\B_i(M)\) containing \(\F\).
\end{thm}

We now give an outline of the proofs of Theorems 1.1 and 1.2. By taking complements, we may consider families in which the union of any \(r\) members has size at most \(n-t\). Suppose that the intersection of a member with \([m]\) is prescribed, say \(A\). There are \(2^{n-m}\) ways to complete \(A\) in the Boolean cube and \(\binom{n-m}{n-k-|A|}\) ways in the uniform case. By assigning these numbers as weights to \(A\), we can prove the two theorems simultaneously by induction on \(m\).

We compare two consecutive constructions in Section~\ref{sec:models}.
In Section~\ref{sec:rank} we consider a minimal counterexample and
study those members to which the last point \(m\) cannot be added.
We call these members \emph{pivots}. The idea of exchanging sets at
the last point goes back to the case \(r=2\) (see~\cite{AK,Fil}).
The critical \(r\)-tuples in our proof play a role similar to that of
the tight pairs in~\cite{Fil}. For \(r\ge3\), however,
the size of one member of a critical tuple need not determine the
sizes of the others. We first show that all pivots have the same
size, say \(s\). It follows that \(m=t+rs\).

This explains why we consider the last \(r\) points together. The
preceding construction uses precisely \(m-r=t+r(s-1)\) points.
In Section~\ref{sec:project} we project the family onto the first
\(m-r\) points. The coefficients that occur in comparing the weights
before and after the projection are the same as those in the
comparison of consecutive constructions. In Section~\ref{sec:gain}
we use exchanges within critical tuples to obtain the desired bound.
The equality argument also determines the extremal families when
two consecutive constructions have the same maximum size.

In Section~\ref{sec:band} we prove Theorem~\ref{containment}
and use it to deduce Theorem~\ref{band}.
In Section~\ref{sec:large} we prove Theorem~\ref{all}. When \(k\)
is close to \((r-1)n/r\), we need a result on perfect matchings in
dense shifted families. Its proof is given in Appendix~A.

\section{Preliminaries}\label{sec:models}

To prove Theorems~\ref{cube} and~\ref{main} simultaneously in
Sections~\ref{sec:models}--\ref{sec:gain}, we take complements.
Then any \(r\) sets leave at least \(t\) points uncovered. Put \(b=r-1\) and let \(\Omega\) be either
\(2^{[n]}\) or \(\binom{[n]}d\). In the latter case we have
\[
 d=n-k,\qquad \delta=2k-n\le t+r-3,\qquad k\le bd .
\]
For the induction we keep \(n\) fixed and vary the number \(m\) of points
on which membership depends. Let \(t\le m\le n\). We say that a family
\(\D\subseteq 2^{[m]}\) is \emph{admissible} if
\begin{equation}\label{adm}
 \left|\bigcup_{j=1}^r D_j\right|\le m-t
 \qquad(D_1,\ldots,D_r\in\D).
\end{equation}
The \emph{lift} of \(\D\) is the family
\(\widehat{\D}=\{A\in\Omega:A\cap[m]\in\D\}\). The lift is admissible
on \([n]\), since at least \(t\) points of \([m]\) remain uncovered. We weight
each \(A\in\D\) by the number of sets in \(\Omega\) with trace \(A\)
on \([m]\). Thus, for
\(q=n-m\), we have
\[
 W_m(\D)=|\widehat{\D}|=\sum_{A\in\D} w_{m,|A|},\qquad
 w_{m,a}=\begin{cases}
 2^q&\text{on the cube},\\
 \binom q{d-a}&\text{on the layer}.
 \end{cases}
\]
We write \(w_a\) for \(w_{m,a}\) when \(m\) is clear.

For a set \(M\) of size \(t+ri\), let
\(\mathcal C_i(M)=\{A\in\Omega:|A\cap M|\le i\}\). We call this family
a \emph{model} and denote its size by \(b_i\). Let
\[
 M_m=\max_{\D\text{ admissible on }[m]}W_m(\D),
 \qquad B_m=\max_{t+ri\le m} b_i .
\]
Clearly, \(M_m\ge B_m\). Both quantities are nondecreasing in \(m\),
since we can use the new point freely.
We shall prove that \(M_m=B_m\) and that the lift of every family
attaining \(M_m\) is a model with \(M\subseteq[m]\). Note that on a
uniform layer two families may have the same lift, since some
weights may be zero. For \(m=n\) every family in \(\Omega\) is its
own lift, and both theorems follow by taking complements.
Throughout the proof on the layer we assume \(k>t\), since any two
\(t\)-sets with at least \(t\) common points coincide.

As \(m\) increases, a new index becomes available only when \(m=t+rs\) for some
\(s\ge1\). To compare it with the preceding model, put
\[
 p=m-r,\quad T=[m]\setminus[p],\quad T'=T\setminus\{m\},\quad
 h=\min\{s,b\},\quad D=p-s+1=t+b(s-1).
\]
We call this step \emph{feasible} if \(w_s>0\). On the layer,
\(s\le(n-t)/r<n/r\le d\). Hence the step is feasible if and only if
\(d-s\le q\), or equivalently, \(k\ge t+bs\). Otherwise
\(\mathcal C_s([m])\) is empty. For \(1\le j\le h\), let
\[
 C_j=\sum_{\ell=j+1}^{r}\binom r\ell w_{s+\ell-j}.
\]
If the step is feasible, let
\[
 c_j=C_j/w_s,\qquad
 \gamma=\sum_{j=1}^h c_j\frac{\binom p{s-j}}{\binom ps}.
\]
On the cube all weights are equal. On the layer we have
\begin{equation}\label{slack}
 2(d-s)-q=t-\delta+(r-2)s\ge 1+(r-2)(s-1).
\end{equation}
In particular \(w_{s+1}\ge w_s\), so \(c_1\ge\binom r2\).
If \(s\ge2\), then \(q-(d-s)\le d-s-u\le d-s\) for \(1\le u\le r-1\).
By the symmetry and unimodality of the binomial coefficients,
\(w_{s+u}\ge w_s\). Consequently, in both cases,
\begin{equation}\label{cbound}
 c_j\ge\sum_{\ell=j+1}^r\binom r\ell,\qquad c_1\ge 2^r-r-1
 \qquad(s\ge2).
\end{equation}

\begin{lem}\label{models}
At a feasible step,
\[
 B_m=B_p+(1-\gamma)_+\,w_s\binom ps .
\]
Among all feasible indices, including zero, the maximum is attained
at one index or at two consecutive indices.
\end{lem}
\begin{proof}
We compare \(\mathcal C_s([m])\) and \(\mathcal C_{s-1}([p])\)
according to the intersection \(X\) of a set with \([p]\). We call
\(X\) its \emph{core}. If \(|X|=s\), we gain the \(w_s\) sets
avoiding \(T\). If \(|X|=s-j\) for \(1\le j\le h\), we lose precisely
the sets containing more than \(j\) points of \(T\), and there are
\(C_j\) such sets. All other cores contribute equally. Hence
\[
 b_s-b_{s-1}=(1-\gamma)w_s\binom ps .
\]
If \(t\le b\), then \(D\le bs\) and
\(\gamma\ge c_1s/D\ge\binom r2/b>1\), so the assertion follows.
Suppose that \(t>b\). We claim that \(\gamma\) increases strictly with
\(s\) through the feasible steps. We may assume that both 1 and 2 are
feasible, which implies \(k\ge t+2b\) on the layer. For fixed
\(j\), the ratios
\[
 \frac{\binom p{s-j}}{\binom ps}
 =\prod_{a=0}^{j-1}\frac{s-a}{bs+t-b+a}
\]
are zero for \(s<j\) and strictly increasing for \(s\ge j\).
On the cube \(c_j\) is constant once \(j\le h\). On the layer we
claim that each ratio
\[
 \frac{w_{s+u}}{w_s}
 =\prod_{a=0}^{u-1}\frac{d-s-a}{k-t-bs+a+1},\qquad 1\le u\le r-1,
\]
is nondecreasing in \(s\). Indeed, for \(s\ge2\), feasibility and
\eqref{slack} imply \(d-s\ge r-1\). For \(s=1\) we have \(d\ge r+1\)
by the first inequality below. Thus all factors are nonnegative.
Comparing the factor indexed by \(a\) at two consecutive steps, we
see that it is nondecreasing if \(bd-k+t-ra-1\ge0\). This follows
from \(a\le r-2\) and
\[
 d=k-\delta\ge k-t-r+3\ge r+1,\qquad
 bd-k+t\ge(r-2)d-r+3\ge r(r-2)+1.
\]
Hence \(c_j\) is nondecreasing once it occurs. The term with \(j=1\)
is strictly increasing, proving our claim. Thus, if
\(b_s\ge b_{s-1}\), then \(b_{s-1}=B_p\), and equality between two
consecutive terms can occur at most once. This proves the lemma.
\end{proof}

We shall need two inequalities for the uniform case. Let \(i\) satisfy
\(m_i=t+ri\le m\) and \(b_i=B_m\). Then
\begin{equation}\label{room}
 k>t+bi,\qquad (r-1)(d-i)\ge n-m_i.
\end{equation}
Indeed, the model is nonempty, so \(k\ge t+bi\). If equality holds,
then \(i\ge1\) and at step \(s=i\) we have \(w_s=1\) and
\(w_{s+1}=d-i\). Since \(k\le bd\) and \(d\ge i+1\),
\[
 \gamma\ge\binom r2\frac{i(d-i)}{k-b}\ge r/2>1
 \qquad\text{by }i(d-i)\ge d-1.
\]
Thus \(b_i<b_{i-1}\), a contradiction. The second inequality in
\eqref{room} follows from
\((r-1)d-n+t+i=(r-3)d+t+i-\delta\ge0\).

\section{Shifting}\label{sec:rank}

In this section we use the shifting method \cite{F87} to study a
minimal counterexample. For a set \(A\), write \(A+x=A\cup\{x\}\)
and \(A-x=A\setminus\{x\}\). A shift \(u\to v\) replaces a member
\(A\) containing \(u\) and avoiding \(v\) by \(A-u+v\) whenever
\(A-u+v\) does not belong to the family. If \(u<v\), we call it a
\emph{right shift}. A family is \emph{right-shifted} if it is fixed by
every right shift.

Note that shifting preserves \eqref{adm}. Indeed, take any \(r\)
members of the shifted family and restore the original sets. If
the union decreases in size, then \(v\) is lost and some unchanged
member \(A\) already contains \(u\). Since \(A\) was unchanged and
\(v\notin A\), the original family also contains \(A-u+v\). Replacing
\(A\) by this set recovers \(v\), while a restored member covers \(u\).
Moreover, shifting within \([m]\) commutes with lifting, as the two
traces involved have the same possible completions outside \([m]\).

We also record the following consequence of a result of
Frankl~\cite[Proposition~8.1]{F87}, which will be used in
Sections~\ref{sec:band} and~\ref{sec:large}.

\begin{lem}\label{prefixlem}
Let \(\D\) be a right-shifted family on \([n]\) in which every \(h\)
members have union of size at most \(n-\ell\), where \(h\ge2\) and
\(\ell\ge1\). For any \(D_1,\ldots,D_h\in\D\), there exists a
\(j\in[n]\) such that
\begin{equation}\label{prefix}
 \sum_{i=1}^h |D_i\cap[j]|\le j-\ell .
\end{equation}
\end{lem}

Indeed, the family \(\F=\{[n]\setminus D:D\in\D\}\) is left-shifted
and \(h\)-wise \(\ell\)-intersecting. Applying Frankl's result to
\(h\) copies of \(\F\), we obtain
\[
 \sum_{i=1}^h |([n]\setminus D_i)\cap[j]|\ge (h-1)j+\ell
\]
for some \(\ell\le j\le n\), which is equivalent to \eqref{prefix}.


To determine the extremal families we need to reverse the shifts.
On the Boolean cube,
Frankl \cite{F79} proved this when the shifted family is an entire model.
For Theorem~\ref{containment} we allow some members of the model
to be missing. On the uniform layer we include the case \(rk=(r-1)n\).

\begin{lem}\label{reverse}
Let \(\D\subseteq\Omega\) be admissible on \([n]\), and suppose that
a shift \(u\to v\) takes \(\D\) to a subfamily \(\D'\) of
\(\mathcal C_i(M)\), where \(|M|=m_i=t+ri\), \(r\ge3\) and \(t\ge1\).
\begin{enumerate}
\item On the cube, if
\(|\mathcal C_i(M)\setminus\D'|/2^n<2^{-m_i-1}/3\), then
\(\D\) is contained in a model of index \(i\).
\item On the layer of \(d\)-sets, if \(\D'=\mathcal C_i(M)\),
\(rd\ge n\) and \(k=n-d>t+(r-1)i\), then \(\D\) is a model of
index \(i\).
\end{enumerate}
In each case the new block can be taken to be \(M\) or \(M-u+v\).
\end{lem}

\begin{proof}
We may assume that \(\D\) has a member outside \(\mathcal C_i(M)\).
Since this member was shifted into the model, \(u\in M\) and
\(v\notin M\). Put \(U=[n]\setminus(M+v)\). Consider the pairs of sets
interchanged by swapping \(u\) and \(v\). Those with exactly one set
in the model have the form
\[
 (E+u)\cup A,\quad (E+v)\cup A,\qquad
 E\in\binom{M-u}{i},\quad A\subseteq U ,
\]
where \(|A|=d-i-1\) on the layer. It suffices to show that
\(\D\) makes the same choice in all pairs it meets.

We first prove (1).
Let \(\xi=2^{m_i+1}|\mathcal C_i(M)\setminus\D'|/2^n<1/3\).
Each trace of the model on \(M+v\) has \(2^{n-m_i-1}\) completions.
Thus at least a proportion \(1-\xi\) of these belong to \(\D'\).
Denote by \(a_E\) and \(b_E\) the corresponding proportions in
\(\D\) for the traces \(E+u\) and \(E+v\), respectively. The shift
preserves their sum and leaves all sets with trace \(E\) unchanged.
Consequently,
\[
 a_E+b_E\ge1-\xi,\qquad
 \Pr(X\in\D\mid X\cap(M+v)=E)\ge1-\xi
 \qquad(X\text{ uniform on }2^{[n]}).
\]
We claim that for any two disjoint \(i\)-sets \(E,E'\) in \(M-u\),
\[
 a_E>0\ \Longrightarrow\ b_{E'}\le\xi,
 \qquad
 b_E>0\ \Longrightarrow\ a_{E'}\le\xi.
\]
Suppose that \(a_E>0\) and \(b_{E'}>\xi\). Fix a member of \(\D\)
with trace \(E+u\) and choose \(r-2\) pairwise disjoint \(i\)-sets
in \((M-u)\setminus(E\cup E')\). Complete \(E'+v\) by a uniformly
chosen subset of \(U\) and one of the \(r-2\) sets by its complement
in \(U\). Since the probabilities that these two sets belong to
\(\D\) sum to more than one, we may choose both in \(\D\).
Each remaining trace also has a completion in \(\D\). These
\(r\) sets cover \(U\) and \(ri+2\) points of \(M+v\), contradicting
\eqref{adm}. The second implication follows by interchanging \(u,v\)
in the choice of traces.

If \(a_E>0\) and \(E\cap E'=\varnothing\), then
\(a_{E'}\ge1-2\xi>0\). Since \(|M|-1\ge3i\), any two \(i\)-sets in
\(M-u\) are disjoint from a common \(i\)-set. Hence either all
\(a_E\) are zero or all are positive. In the latter case every
\(b_E\le\xi\), so every \(a_E\ge1-2\xi>\xi\). Our second implication
now gives \(b_E=0\) for every \(E\). The required block is \(M\) in
the first case and \(M-u+v\) in the second.

We now prove (2).
Put \(N=|U|=n-m_i-1\) and \(a=d-i-1\). Since \(rd\ge n\ge t+ri\)
and \(k>t+(r-1)i\), we have \(0\le a<a+1\le N\).
As \(\D'\) is the whole model, \(\D\) contains exactly one set of
each pair \((E,A)\) with \(|A|=a\). We claim that the choices for
\((E,A)\) and \((E',A')\) agree whenever
\[
 E\cap E'=\varnothing,\qquad |A\cup A'|\ge N-(r-2)(a+1).
\]
Indeed, choose \(r-2\) further pairwise disjoint \(i\)-sets in
\((M-u)\setminus(E\cup E')\). We can complete each of them by
any \((a+1)\)-subset of \(U\), since these members of the model were
unaffected by the shift. By the second inequality, we can cover
\(U\setminus(A\cup A')\) in this way. Opposite choices would give
a union of size \(N+ri+2=n-t+1\), a contradiction.

Now suppose that \(|A\cup A'|\le a+1\), with no restriction on
\(E,E'\). We find a third pair satisfying both conditions with
each of the first two pairs. Its core can avoid \(E\cup E'\) since
\(m_i-1\ge3i\). If \(N-(r-2)(a+1)\le a\), any \(a\)-subset of \(U\)
will do. Otherwise \(N\ge2a+2\), so we can choose an \(a\)-set
disjoint from \(A\cup A'\). This suffices since
\[
 N-(r-2)(a+1)=2a+n-rd-t+1\le2a .
\]
Since single exchanges connect all \(a\)-subsets of \(U\), all choices
agree, proving the lemma.
\end{proof}

Suppose to the contrary that there is an admissible family on
\([m]\) of weight at least \(B_m\) whose lift is not a model with
block in \([m]\). Choose \(m\) as small as possible. Clearly,
\(m>t\), since only the empty set can occur when \(m=t\). Thus,
for \(t\le j<m\), we have \(M_j=B_j\) and the lift of each
maximizing family is a model with block in \([j]\).

We shall exchange sets of different sizes. As some weights on the
layer may vanish, we first assign positive weights \(v_a\) to all
ranks. Let \(0<\x<1\). On the cube put \(v_a=2^q(1+\x)^a\).
On the layer let \(f_\x(z)=z\) for integers \(z>0\) and
\(f_\x(z)=\x^{1-z}\) for \(z\le0\). Define \(v_a\), \(0\le a\le n\), by
\begin{equation}\label{ratio}
 v_d=1,\qquad
 g(a):=\frac{v_{a+1}}{v_a}
   =(1+\x)\frac{f_\x(d-a)}{f_\x(q-d+a+1)}\qquad(0\le a<n).
\end{equation}
For consecutive ranks in \([d-q,d]\), these are the usual binomial
ratios multiplied by \(1+\x\). Outside this interval the weights tend
to zero as \(\x\to0\). Hence \(v_a\to w_a\) in both cases. We use
\(g(a)=v_{a+1}/v_a\) also on the cube.

Since there are only finitely many families on \([m]\), we may choose
\(\x\) so small that all strict inequalities between their original
weights are preserved. Among the counterexamples on \([m]\), choose
\(\D\) with maximum \(v\)-weight and, subject to this, with
\(\sum_{A\in\D}\sum_{x\in A}x\) as large as possible.
Then \(W_m(\D)=M_m\), since any family of larger original weight
would also be a counterexample.

Adding a set to \(\D\) while preserving admissibility would leave
the lift unchanged by the maximality of \(W_m(\D)\), but would
increase the \(v\)-weight. Hence \(\D\) is inclusion-maximal and in
particular is a down-set. Moreover, a right shift changing \(\D\)
would preserve both weights and increase the sum of the labels.
Thus its lift would have to be a model with block in \([m]\).
Since such a model is optimal, \eqref{room} applies on the layer.
By Lemma~\ref{reverse}, \(\widehat{\D}\) would itself be a model
with block in \([m]\), a contradiction. Thus \(\D\) is right-shifted.

Put \(L=m-t\) and define
\[
 \D_0=\{D\in\D:m\notin D\},\quad
 \D_1=\{D\subseteq[m-1]:D+m\in\D\},\quad \PP=\D_0\setminus\D_1.
\]
Since \(\D\) is a down-set, \(\D_1\subseteq\D_0\). Take any \(r\)
members of \(\D_1\) and add \(m\) to each of them. The resulting
sets belong to \(\D\), so the original \(r\) sets cover at most
\(m-t-1\) points. Thus \(\D_1\) is admissible on \([m-1]\). If \(\PP=\varnothing\), then \(\D_1\)
and \(\D\) have the same lift, contrary to the minimality of \(m\).
We call the members of \(\PP\) \emph{pivots}.

An \(r\)-tuple in \(\D_0\) is called \emph{critical} if its union
has size \(L\). Each entry is a pivot, since otherwise we could
adjoin \(m\) to it. Moreover, the entries are pairwise disjoint.
Indeed, if two entries contain \(x\), then replacing \(x\) by \(m\)
in one of them gives a union of size \(L+1\), as \(\D\) is
right-shifted.

Conversely, each pivot \(F\) belongs to a critical tuple. By
maximality, adding \(F+m\) to \(\D\) violates \eqref{adm}. Deleting
\(m\) from all entries of a violating tuple gives the desired tuple.
Thus \(F\) is maximal in \(\D_0\), since replacing it by a proper
superset would either increase the union or give a critical tuple
with two intersecting entries. In particular, all pivots are nonempty
as \(L>0\).

We say that a tuple \emph{meets} a family if one of its entries
belongs to that family. The following observation will be used
repeatedly. If \(I,J\subseteq\PP\) are disjoint and every critical
tuple meeting \(I\) also meets \(J\), then
\begin{equation}\label{exchange}
 \sum_{F\in I}v_{|F|+1}\le\sum_{F\in J}v_{|F|}.
\end{equation}
To see this, delete all members of \(J\) from \(\D\) and add
\(F+m\) for each \(F\in I\). The resulting family is admissible.
Otherwise, deleting \(m\) from a violating tuple gives a critical
tuple meeting \(I\) and avoiding \(J\), since no member of \(J\)
could be extended by \(m\).

Suppose that \eqref{exchange} fails. This exchange increases the
\(v\)-weight and hence cannot decrease the original weight. By our
choice of \(\D\), the resulting lift must be a model
\(\mathcal C_i(M)\) with \(M\subseteq[m]\). In particular,
\(W_m(\D)=M_m=B_m\). It remains to rule out this possibility.

Write \(m_i=|M|\) as in \eqref{room}. Every member of
\(\mathcal C_i(M)\) avoiding
\(m\) already belongs to \(\widehat{\D}\), and every member of
\(\widehat{\D}\) containing \(m\) belongs to the model. We call a
member of \(\widehat{\D}\) outside the model \emph{bad}. Since
the two families have the same size, it suffices to show that
there is no bad member.

If \(m\in M\), then replacing a point of \(M\) in a bad member by
\(m\) gives another bad member by right shifting, a contradiction.

Suppose that \(m\notin M\). By the same argument, every bad member
meets \(M\) in exactly \(i+1\) points. Let \(\mathcal H\) be the
family of these traces on \(M\), and let \(\mathcal K\) be the
family of \(i\)-subsets of \(M\) disjoint from at least one member
of \(\mathcal H\).

No member of \(\widehat{\D}\) containing \(m\)
has a trace \(E\in\mathcal K\) on \(M\).
Otherwise, choose such a member and a bad member whose trace is
disjoint from \(E\). Choose \(r-2\) more disjoint \(i\)-sets in \(M\)
avoiding both traces. All model members with these traces avoiding
\(m\) belong to \(\widehat{\D}\). On the cube we may include all
points outside \(M\) except \(m\) in each of these sets.
On the layer we may cover all remaining points outside \(M\)
with \(r-2\) tails of size \(d-i\) avoiding \(m\). Indeed, by
\eqref{room}, \(d-i\le n-m_i-1\), and the member with trace \(E\)
already covers \(d-i\) points outside \(M\), leaving at most
\((r-2)(d-i)\). In either case the union has size at least
\(n-m_i+ri+1=n-t+1\), a contradiction.

By replacing any point of the trace of a bad member by \(m\), we
see that no \(i\)-subset of a member of \(\mathcal H\) belongs to
\(\mathcal K\). Thus any two members of \(\mathcal H\), possibly
equal, have at least two common points. In particular,
\(\mathcal H=\varnothing\) if \(i=0\).

Suppose that \(\mathcal H\ne\varnothing\). Then \(i\ge1\) and
\(m_i=t+ri\ge2i+2\). We show that
\(|\mathcal K|>|\mathcal H|\). Consider a cyclic ordering of \(M\)
in which \(c>0\) members of \(\mathcal H\) occur as intervals.
Number the positions cyclically so that one such interval starts
at zero. Since each of the others meets it in at least two points,
its starting position is within \(i-1\) positions of zero. For
\(1\le j<i\), the intervals starting at \(-j\) and \(i-j\) have
only one common point. Thus \(c\le i\).

For each such interval, the \(i\)-intervals disjoint from it have
\(m_i-2i\) consecutive starting positions. The first positions of these
\(c\) runs are distinct. Each time we extend
all runs by one position their union grows by at least one unless
it already covers the circle. Hence the number of intervals in
\(\mathcal K\) is at least
\[
 m_i-2i+c-1>c\frac{m_i-i}{i+1}.
\]
Indeed, multiplying the difference by \(i+1\) gives
\((i+1-c)(m_i-2i-1)>0\). In a uniformly random cyclic ordering, a
fixed \(j\)-set is an interval with probability \(m_i/\binom{m_i}j\)
for \(j=i,i+1\). Averaging the above inequality and using
\(\binom{m_i}{i+1}/\binom{m_i}i=(m_i-i)/(i+1)\) gives
\(|\mathcal K|>|\mathcal H|\), since \(c>0\) with positive probability.

Each trace in \(\mathcal H\) gives at most \(2^{n-m_i-1}\) bad members
on the cube or \(\binom{n-m_i-1}{d-i-1}\) on the layer. By the preceding argument,
each trace in \(\mathcal K\) gives exactly this many missing model
members containing \(m\). These numbers are positive. Thus more
members are missing from the model than there are bad members, a
contradiction. Hence \(\widehat{\D}=\mathcal C_i(M)\), contrary to
our choice of \(\D\). This proves \eqref{exchange}.

\begin{lem}\label{rank}
We have \(m=t+rs\) for some integer \(s\ge1\), and every pivot has
size \(s\). In \eqref{exchange} we have \(|I|\le |J|\), strictly if
\(I\ne\varnothing\).
\end{lem}
\begin{proof}
Let \(P_+\) and \(P_-\) be the families of pivots of size greater
than and less than \(L/r\), respectively. Since the sizes of the
entries in a critical tuple sum to \(L\), a critical tuple meeting
one of these families also meets the other.

We first show that if two entries of a critical tuple have sizes
\(a,c\), then \(g(a)g(c)\ge(1+\x)^2\). This is clear on the cube.
On the layer, since the other \(r-2\) entries are nonempty, we have
\begin{equation}\label{pair}
 a+c\le m-t-(r-2)\le m-\delta-1=2d-q-1 .
\end{equation}
It follows that \(d-a\ge q-d+c+1\) and \(d-c\ge q-d+a+1\).
As \(f_\x\) is increasing, \eqref{ratio} gives the desired inequality.

Now, for each \(u>0\), let \(I\) consist of all \(F\in P_+\) with
\(1/g(|F|)>u\) and \(J\) of all \(G\in P_-\) with
\(g(|G|)>(1+\x)^2u\). By the preceding inequality, every critical
tuple meeting \(I\) also meets \(J\). Integrating \eqref{exchange}
over \(u>0\), each \(F\in P_+\) contributes
\(v_{|F|+1}/g(|F|)=v_{|F|}\). Applying \eqref{exchange} again
with \(I=P_-\) and \(J=P_+\), we obtain
\[
 \sum_{F\in P_+}v_{|F|}
 \le (1+\x)^{-2}\sum_{G\in P_-}v_{|G|+1}
 \le (1+\x)^{-2}\sum_{F\in P_+}v_{|F|}.
\]
Hence \(P_+=\varnothing\). Since each pivot lies in a critical
tuple, \(P_-=\varnothing\) as well. Thus all pivots have size
\(s=L/r\). Taking \(a=c=s\) gives \(g(s)\ge1+\x>1\), so
\eqref{exchange} yields \(g(s)|I|\le|J|\), as required.
\end{proof}

Finally, the lift of \(\D_1\) from \([m-1]\) is obtained from
\(\widehat{\D}\) by deleting precisely the completions of the pivots
that avoid \(m\). There are \(w_s|\PP|\) such sets. If \(w_s=0\),
the two lifts coincide, contradicting the minimality of \(m\).
Thus the step \(m=t+rs\) is feasible.

\section{A projection lemma}\label{sec:project}

By Lemma~\ref{rank}, all pivots have the same size \(s\) and
\(m=t+rs\). To apply induction, we construct an admissible family on
\([p]\), where \(p=m-r\). We use the notation of Section~\ref{sec:models}.

For each core \(X\subseteq[p]\), let
\(\U_X=\{Y\subseteq T:X\cup Y\in\D\}\). We group the pivots \(F\)
according to \(|F\cap T'|\) and whether replacing \(F\cap T'\) by
any set of the same size in \(T\) yields a member of \(\D\).
For \(0\le j\le h\), let
\[
 \G_j=\left\{F\in\PP:|F\cap T'|=j,\ \binom Tj\subseteq\U_{F\cap[p]}\right\},
 \qquad a_j=\frac{|\G_j|}{\binom bj}.
\]
Let \(\G=\bigcup_j\G_j\) and \(\R=\PP\setminus\G\). In particular,
\(\G_0\) consists of all pivots contained in \([p]\). The denominator in \(a_j\)
counts the possible \(j\)-subsets of \(T'\) for a given core.
Thus \(a_j\le\binom p{s-j}\).

\begin{lem}\label{project}
Let \(m=t+rs\) be a feasible step, so \(w_s>0\).
Suppose \(\D\) is an inclusion-maximal right-shifted admissible family
on \([m]\) whose pivots all have size \(s\). There is a random
admissible family \(\A\) on \([p]\) such that
\begin{equation}\label{projection}
 W_m(\D)\le\E W_p(\A)+w_sa_0-\sum_{j=1}^h C_j a_j-w_{s+1}|\R|.
\end{equation}
\end{lem}
\begin{proof}
For a core \(X\), let \(x=|X|\). Call \(X\) large if
\(x\ge s\) and small otherwise. The random sets \(R_x,Z_x\subseteq T\)
will be chosen simultaneously for all cores.
\begin{itemize}
\item On the cube, choose \(R\subseteq T\) uniformly at random, put \(R_x=R\)
and \(Z_x=T\setminus R\) for every \(x\), and denote the resulting
family by \(\A_R\).
\item On the layer, we need only consider cores with
\(0\le d-x\le q+r\), since the others have no completions. Choose a
uniformly random ordering of \([n]\setminus[p]\). Let \(R_x\) and \(Z_x\)
consist of the points of \(T\) among the first and the last \(d-x\)
positions, respectively.
\end{itemize}
Let \(R_x^*=R_x\) if \(R_x\ne\varnothing\), and let \(R_x^*=\{m\}\)
otherwise. We include a large core \(X\) in \(\A\) if
\(R_x^*\in\U_X\). For a small core \(X\), we require that every
subset of \(Z_x\) of size at most \(s-x\) belong to \(\U_X\).

We first show that \(\A\) is admissible. Suppose to the contrary that
the union of some \(r\) members of \(\A\) has size
\(P\ge p-t+1=rs-r+1\). Since \(P>r(s-1)\), one of these members,
say \(X\), is large. Replace each empty member by a copy of \(X\).
This does not change the union. Denote the resulting sizes by \(x_i\)
and put \(S=\sum x_i\) and \(J=\sum (s-x_i)_+\).

We now extend these cores to members of \(\D\). Adjoin \(R_x^*\)
to \(X\) and leave the other large cores unchanged. If there are
small cores, let \(y\) be the largest of their sizes. By our choice
of the sets \(Z_{x_i}\), each small core satisfies
\(Z_y\subseteq Z_{x_i}\). Thus we can distribute as many distinct
points of \(Z_y\setminus R_x^*\) as possible among the small cores,
adding at most \(s-x_i\) points to the \(i\)th core. All the resulting
sets belong to \(\D\), since \(\D\) is a down-set.

Suppose we have used \(v\) distinct points of \(T\). We can obtain a union
of size at least \(\min\{P+r,S+v\}\). Indeed, keep one occurrence
of each core point and right-shift the remaining \(S-P\) occurrences
to unused points of \(T\) as long as possible.

Since \(P+r\ge rs+1\), it suffices to show that \(S+v\ge rs+1\).
If we have added \(J\) points to the small cores, then
\(S+v\ge S+J+1\ge rs+1\), since \(R_x^*\ne\varnothing\).
This includes the case \(J=0\). Otherwise, \(v=|R_x^*\cup Z_y|\).
On the cube we have \(v=r\) and \(S\ge P\), as desired.
On the layer, any point of \(T\) still missing lies between the
first \(d-x\) and the last \(d-y\) positions. Hence
\[
 r-v\le \big(q+r-(d-x)-(d-y)\big)_+=(x+y-p+\delta)_+.
\]
If the right-hand side is zero, we are done. Otherwise, since the
other \(r-2\) members are nonempty, we have
\[
 S+v\ge x+y+r-2+r-(x+y-p+\delta)
       =m+r-2-\delta\ge m-t+1.
\]
In either case we obtain \(r\) members of \(\D\) whose union has size
at least \(m-t+1\), a contradiction to \eqref{adm}.

It remains to compare \(\E W_p(\A)\) with \(W_m(\D)\).
For each core under consideration and each \(Y\subseteq T\), we have
\[
 w_{p,x}\Pr(R_x=Y)=w_{p,x}\Pr(Z_x=Y)=w_{m,x+|Y|}.
\]
On the layer, this follows by counting the completions of \(X\cup Y\)
on the \(q\) points outside \([m]\). On the cube, both sides equal
\(2^q\). For the omitted cores all the corresponding weights are
zero. In particular, we have considered every core of a pivot, since
\(w_s>0\) implies \(0\le d-x=d-s+j\le q+r\) for \(j=s-x\le r-1\).

For a large core \(X\), the only possible loss occurs when
\(R_x=\varnothing\), \(X\in\D\) and \(X+m\notin\D\). In this case
\(X\in\G_0\). Thus the total loss is \(w_s a_0\).

Now let \(X\) be a small core. Whenever \(Z_x\in\U_X\), we have
\(X\in\A\) by downward closure. We estimate the gain from those
\(Y\notin\U_X\) for which \(Z_x=Y\) still gives \(X\in\A\).
Suppose \(X\) is the core of a pivot. Let \(j=s-x\) and
\(\mathcal Z_X=\{Z\in\binom{T'}j:X\cup Z\in\PP\}\).

If \(\binom Tj\subseteq\U_X\), then \(X\in\A\) for every choice of
\(Z_x\). For \(\ell>j\), choose an \(\ell\)-subset \(Y\) of \(T\)
uniformly at random, and then a uniform \(j\)-subset \(Z\) of
\(Y\cap T'\). By symmetry, \(Z\) is uniform on \(\binom{T'}j\).
If \(Z\in\mathcal Z_X\), then \(Y\notin\U_X\), since the pivot
\(X\cup Z\) is maximal in \(\D_0\) and cannot be extended by \(m\).
Thus at least a fraction \(|\mathcal Z_X|/\binom bj\) of the
\(\ell\)-subsets are missing. Summing over \(\ell>j\), we obtain a
gain of at least \(C_j|\mathcal Z_X|/\binom bj\).

If \(\binom Tj\not\subseteq\U_X\), consider \(Y=Z+m\) for each
\(Z\in\mathcal Z_X\). Although \(Y\notin\U_X\), every \(j\)-subset of
\(Y\) is either \(Z\) or a right shift of \(Z\), and hence belongs
to \(\U_X\). Thus \(Z_x=Y\) gives \(X\in\A\). These distinct sets
\(Y\) contribute \(w_{s+1}|\mathcal Z_X|\).
Summing over all cores gives \eqref{projection}.
\end{proof}

\section{Proofs of Theorems~\ref{cube} and~\ref{main}}\label{sec:gain}

To compare the loss from \(\G_0\) in Lemma~\ref{project} with
the gains from the other pivots, we exchange points of \([p]\)
with points of \(T'\). Throughout this section, \(w_s>0\).

Fix \(z\in T'\) and let \(\R_z=\{W\in\R:z\in W\}\).
For \(F\in\G_j\) with \(z\notin F\) and \(W\in\G_i\) with
\(z\in W\), we count the unsuccessful exchanges in the two directions.
Let
\begin{align*}
 \ell_z(F)&=\bigl|\{x\in F\cap[p]:F-x+z\notin\G_{j+1}\}\bigr|
       &&(j<h),\\
 m_z(W)&=\bigl|\{y\in[p]\setminus W:W-z+y\notin\G_{i-1}\}\bigr|
       &&(i\ge1).
\end{align*}
Set \(\ell_z(F)=0\) at \(j=h\), where either \(F\) contains all of
\(T'\) or \(F\cap[p]=\varnothing\).

\begin{lem}\label{gain}
In addition to the hypotheses of Lemma~\ref{project}, assume the
following exchange property. Whenever \(I,J\subseteq\PP\) are disjoint,
\(I\ne\varnothing\), and every critical tuple meeting \(I\) meets \(J\),
we have \(|I|<|J|\). Then
\begin{equation}\label{needed}
 |\R|+\sum_{j=1}^h c_j a_j\ge \min\{1,\gamma\}a_0 .
\end{equation}
Equality implies that for every \(z\in T'\),
\begin{equation}\label{gain-equality}
 \ell_z(F)=0\quad(F\in\G_0),\qquad
 m_z(W)=0\quad(W\in\G_1,\ z\in W).
\end{equation}
\end{lem}

\begin{proof}
By Lemma~\ref{rank}, the family chosen in Section~\ref{sec:rank}
satisfies the exchange property. We shall use only \(|I|\le |J|\)
to prove \eqref{needed}. The strict inequality is needed for
\eqref{gain-equality}.

As in the proof of Lemma~\ref{rank}, for each \(0<u<1\) we select a
family \(I\) of pivots and mark a family \(J\) for deletion. We then
integrate \(|I|\le |J|\) over \(u\), using
\(\int_0^1\mathbf 1_{\{v>u\}}\,du=\min\{1,v\}\) for \(v\ge0\).
Note that the resulting inequality is strict if \(I\ne\varnothing\)
on an interval of positive length.

We first consider an unsuccessful exchange. Let \(F\in\G_j\) with
\(z\notin F\) and \(j<h\), and let \(x\in F\cap[p]\). For any
\((j+1)\)-subset of \(T\), we may adjoin \(j\) of its points to
\(F\cap[p]\) and shift \(x\) to the remaining point. Hence
\(F-x+z\in\D_0\), and if it is a pivot, it belongs to \(\G_{j+1}\).
Consequently,
\begin{equation}\label{gain-extension}
 (F-x+z)+m\in\D \qquad\text{for each \(x\) counted by \(\ell_z(F)\)}.
\end{equation}

Suppose that \(\ell_z(F)>0\) and consider a critical tuple containing
\(F\). If \(z\) is outside the union, then replacing \(F\) by the
set in \eqref{gain-extension} adds \(z\) and \(m\) to the union
and removes only \(x\), a contradiction. Since the entries are
pairwise disjoint, exactly one of them, say \(W\), contains \(z\).
If \(W\in\G\), we claim that
\begin{equation}\label{local}
 m_z(W)\ge \ell_z(F)+\tau,\qquad \tau=(D-bs)_+=(t-b)_+ .
\end{equation}
We call a point of \([m-1]\) outside the union of the tuple an
\emph{outside point}. Of the \(t-1\) outside points at most \(r-2\)
belong to \(T'\), since \(z\in W\). Thus at least \(\tau\) belong
to \([p]\). For any \(x\) counted by \(\ell_z(F)\), consider
\[
 F\longmapsto(F-x+z)+m,\qquad W\longmapsto W-z+y .
\]
If \(y=x\), the union gains \(m\) and loses nothing. If \(y\) is
an outside point in \([p]\), the union gains \(m,y\) and loses \(x\).
Thus \(W-z+y\notin\D\) in both cases. All the counted \(x\)'s
and all outside points in \([p]\) contribute to \(m_z(W)\), proving
\eqref{local}.

We next count the exchanges between \(\G_j\) and \(\G_{j+1}\) in
both directions. Let \(e_j=\binom{r-2}{j}\), so that \(e_b=0\).
For \(0\le j<h\), we have
\begin{equation}\label{double}
 (D+j)a_{j+1}-(s-j)a_j
 =\frac{1}{b e_j}\sum_{z\in T'}
 \left(\sum_{\substack{W\in\G_{j+1}\\z\in W}}m_z(W)
       -\sum_{\substack{F\in\G_j\\z\notin F}}\ell_z(F)\right).
\end{equation}
Indeed, each member of \(\G_j\) admits \((s-j)(b-j)\) choices of
\(x,z\), and each member of \(\G_{j+1}\) admits \((j+1)(D+j)\)
choices of \(z,y\) for the reverse exchange. Every successful
exchange is counted once in each direction. Subtracting the two
counts gives \eqref{double}, since
\((b-j)\binom bj=(j+1)\binom b{j+1}=b e_j\).

If all exchanges were successful, then \eqref{double} would give
\(a_j=a_0\binom p{s-j}/\binom ps\), and hence
\(\sum_{j=1}^h c_j a_j=\gamma a_0\). To deal with unsuccessful
exchanges, we use \eqref{local} and distinguish two cases.

\smallskip
\noindent\textbf{Case 1.} \(D\le c_1s\) or \(s=1\).

We first derive a bound valid for all \(D,s\) by considering only
exchanges between \(\G_0\) and \(\G_1\).
Fix \(z\in T'\) and select all \(F\in\G_0\) with \(\ell_z(F)>su\).
Among the pivots containing \(z\), mark for deletion all members
of \(\R_z\), all members of \(\G_i\) with \(i\ge2\), and all
\(W\in\G_1\) with \(m_z(W)>su\). By \eqref{local}, every critical
tuple containing a selected pivot contains a marked pivot.
Since the two classes are disjoint, we may apply the exchange property.
After integration, each \(F\in\G_0\) contributes \(\ell_z(F)/s\),
whereas each \(W\in\G_1\) containing \(z\) contributes
\(\min\{1,m_z(W)/s\}\le m_z(W)/s\). It follows that
\begin{equation}\label{gain-first-point}
 \sum_{F\in\G_0}\frac{\ell_z(F)}s
 \le |\R_z|+\sum_{\substack{W\in\G_1\\z\in W}}\frac{m_z(W)}s
       +\sum_{i=2}^h \bigl|\{W\in\G_i:z\in W\}\bigr|.
\end{equation}
Summing over \(z\), dividing by \(b\), and applying \eqref{double}
at \(j=0\) yields
\begin{equation}\label{first}
 a_0\le (D/s)a_1+\sum_{i=2}^h e_{i-1}a_i+|\R|,
\end{equation}
since \(i\binom bi=b e_{i-1}\) and \(\sum_z|\R_z|\le b|\R|\).

If \(D\le c_1s\), then \(\gamma\ge c_1s/D\ge1\), and
\eqref{first} proves \eqref{needed} because
\(c_i\ge\binom r{i+1}\ge e_{i-1}\) for \(i\ge2\) by \eqref{cbound}.
If \(s=1\) and \(D>c_1\), then \(h=1\) and multiplying
\eqref{first} by \(\gamma=c_1/D<1\) suffices.
In both cases equality requires equality in \eqref{gain-first-point}
for every \(z\). Any positive \(\ell_z(F)\) on \(\G_0\) would make
the integrated inequality strict. Once the left side vanishes,
every term on the right must vanish too, proving \eqref{gain-equality}.

\smallskip
\noindent\textbf{Case 2.} \(D>c_1s\) and \(s\ge2\).

In this case the coefficient \(D/s\) of \(a_1\) in \eqref{first}
is too large. We shall therefore use \eqref{double} for all
\(0\le j<h\). Note that by \eqref{cbound},
\[
 \tau=D-bs>(2^r-2r)s\ge bs .
\]
We multiply \eqref{double} by \(Q_j\) and sum over \(j\). To obtain
the coefficient \(c_i\) of \(a_i\) for \(i=h,h-1,\ldots,1\), we
define \(Q_h=0\) and
\[
 Q_{i-1}=\frac{c_i+(s-i)Q_i}{D+i-1}
 \qquad(i=h,h-1,\ldots,1).
\]
The coefficient of \(c_i\) in \(sQ_0\) is
\(\prod_{j=0}^{i-1}\frac{s-j}{D+j}=\binom p{s-i}/\binom ps\),
so \(sQ_0=\gamma\). Replace \(Q_0\) by \(\min\{Q_0,1/s\}\).
Now \(sQ_0=\min\{1,\gamma\}\), and
\begin{equation}\label{linear}
 \sum_{i=1}^h c_i a_i\ge
 \min\{1,\gamma\}a_0+
 \sum_{j=0}^{h-1}Q_j\bigl((D+j)a_{j+1}-(s-j)a_j\bigr).
\end{equation}
Indeed, the coefficient of \(a_0\) on the right is zero, those of
\(a_i\) for \(i\ge2\) are \(c_i\), and the coefficient of \(a_1\)
can only have decreased.

Put \(\alpha_j=Q_j/e_j\) for \(0\le j<h\). We shall use
\begin{equation}\label{alpha}
 0<\alpha_j\le 1/s,\qquad
 \alpha_0\tau\ge b,\qquad
 \alpha_{i-1}\tau\ge1\quad(2\le i\le\min\{h,r-2\}).
\end{equation}
We first verify the upper bound. By definition,
\(c_i=\sum_{u=1}^{r-1}\binom r{u+i}w_{s+u}/w_s\).
For \(2\le i\le h\), the following ratio decreases with \(u\) until
the numerator vanishes. Hence
\[
 \frac{\binom r{u+i}}{\binom r{u+1}}
 \le\frac{\binom r{i+1}}{\binom r2}
 =\frac{2e_{i-1}}{i(i+1)}
 \qquad(1\le u\le r-1).
\]
This gives \(c_i\le c_1e_{i-1}/3\). Also
\(e_i\le(r-2)e_{i-1}\le 2c_1e_{i-1}/3\), since \(c_1\ge\binom r2\).
We now proceed by backward induction, starting with
\(Q_h=0\le e_h/s\). If \(Q_i\le e_i/s\), then
\[
 0<Q_{i-1}\le\frac{c_i+e_i}{D}
 \le\frac{c_1 e_{i-1}}D\le\frac{e_{i-1}}s
 \qquad(2\le i\le h).
\]
Truncation gives the upper bound for \(\alpha_0\) and leaves
\(\alpha_0\ge c_1/D\), since \(D>c_1s\). As \(D=\tau+bs\le2\tau\)
and \(c_1\ge2b\), this proves \(\alpha_0\tau\ge b\).
For \(2\le i\le\min\{h,r-2\}\) we have \(r\ge4\) and
\[
 \alpha_{i-1}\ge\frac{\binom r{i+1}}{e_{i-1}(D+i-1)}
 =\frac{r(r-1)}{i(i+1)(D+i-1)}
 \ge\frac{r}{(r-2)(\tau+rs)}\ge\frac1\tau .
\]
Here \(i\le s\) gives \(D+i-1\le\tau+rs\), and the last step uses
\(2\tau>2(2^r-2r)s\ge r(r-2)s\), since \(2^{r+1}\ge r(r+2)\)
by induction from \(r=4\). This proves \eqref{alpha}.
If \(h=b\), the final weight satisfies
\begin{equation}\label{last}
 \alpha_{b-1}=\frac{c_b}{H}\ge\frac1H,\qquad
 H=D+r-2=t-1+bs ,
\end{equation}
because \(e_{b-1}=1\) and \(c_b=w_{s+1}/w_s\ge1\).

We are now ready to apply the exchange property. Fix \(z\in T'\).
For \(F\in\G_j\) with \(z\notin F\), let
\(\theta_F=\alpha_j\ell_z(F)\) if \(j<h\) and \(\theta_F=0\)
otherwise. For \(W\in\G_i\) with \(z\in W\), let
\(\lambda_W=\alpha_{i-1}m_z(W)\). In view of \eqref{double}
and \eqref{linear}, the following inequality will suffice.
\begin{equation}\label{one}
 \sum_{\substack{F\in\G\\z\notin F}}\theta_F
 \le |\R_z|+\sum_{\substack{W\in\G\\z\in W}}\lambda_W .
\end{equation}
By \eqref{alpha}, \(\theta_F\le1\). Select all \(F\) with
\(\theta_F>u\), and mark for deletion all members of \(\R_z\) and
all \(W\) with \(\lambda_W>u\). Let \(F\) be a selected pivot.
By the argument preceding \eqref{local}, every critical tuple containing \(F\) has a unique
entry \(W\) containing \(z\). If \(W\in\G_i\) with \(i\le r-2\),
then \eqref{local} and \eqref{alpha} imply \(\lambda_W\ge1\).
Thus, if \(h<b\), every such tuple contains a marked pivot, and
integration gives \eqref{one}.

It remains to consider the case \(h=b\). The only difficulty arises
when \(W\in\G_b\) and \(\lambda_W\le u\). Then \(W\) contains
all of \(T'\), and at least \(H(1-u)\) reverse exchanges succeed.
We shall exchange \(z\) with a point of a third entry \(B\), leaving
\(F\) unchanged, and then apply \eqref{local} again.

To this end, we first specify which additional pivots to mark,
independently of the choice of the critical tuple. For \(B\in\G_0\),
let
\[
 e(B)=\bigl|\{y\in B:B-y+z\in\G_1,\ m_z(B-y+z)\ge\tau\}\bigr|,
 \qquad \eta_B=\frac{(r-2)e(B)}{H-s}.
\]
We also mark for deletion every unselected \(B\in\G_0\) with
\(\eta_B>1-u\).

We claim that every such tuple with \(\lambda_W\le u\) contains
one of these additional pivots. Indeed, since \(T'\subseteq W\), all other
entries of the tuple belong to \(\G_0\) by disjointness. For each
such entry \(B\), let
\[
 g_B=\bigl|\{y\in B:W-z+y\in\G_{b-1}\}\bigr| .
\]
We have \(g_B\le s-\ell_z(B)\), since each \(y\) counted by
\(\ell_z(B)\) gives \(W-z+y\notin\D\) by the two replacements
proving \eqref{local}, with \(B\) in place of \(F\).
The \(H\) points of \([p]\setminus W\) are partitioned into the
entries \(B\ne W\) and the outside points. By the proof of
\eqref{local} applied to \(F,W\), every outside point is counted by
\(m_z(W)\). Thus, every successful reverse exchange from \(W\)
is counted by exactly one \(g_B\). Since \(\lambda_W\le u\) and
\(\theta_F>u\), it follows from \eqref{last} and \(\alpha_0\le1/s\)
that
\[
 \sum_{B\ne W}g_B=H-m_z(W)\ge H(1-u),\qquad
 g_F\le s-\ell_z(F)<s(1-u).
\]
Consequently, among the \(r-2\) entries other than \(F\) and \(W\)
there is one, say \(B\), such that
\[
 g_B>\frac{H-s}{r-2}(1-u)\ge s(1-u)
\]
because \(H-s=(r-2)s+t-1\). Hence
\(\theta_B\le(s-g_B)/s<u\), so \(B\) is unselected.

We show that \(e(B)\ge g_B\). Let \(y\) be any point counted by
\(g_B\) and let \(U=B-y+z\). By right shifting, \(U\in\D_0\).
Replacing \(B,W\) by \(U,W-z+y\) preserves the union, so we obtain
another critical tuple. Thus \(U\) is a pivot. Moreover, \(U\in\G_1\),
since \(y\) can be shifted to any point of \(T\). As \(B\ne F\), the
new tuple still contains \(F\), and \(\ell_z(F)>0\) is unchanged.
Applying \eqref{local} to \(F,U\), we get
\(m_z(U)\ge\ell_z(F)+\tau\). Hence \(y\) is counted by \(e(B)\),
as desired. It follows that \(\eta_B\ge(r-2)g_B/(H-s)>1-u\).
Thus \(B\) is marked, proving the claim.

We now show that the additional deletions are accounted for by
the difference between \(\lambda_U\) and \(\min\{1,\lambda_U\}\)
for the pivots \(U\) obtained above.
For a fixed \(U\in\G_1\) containing \(z\) with \(m_z(U)\ge\tau\),
the pairs \((B,y)\) counted by \(e(B)\) that produce \(U\) are in
bijection with the points \(y\in[p]\setminus U\) for which
\(U-z+y\in\G_0\). The inverse takes \(y\) to \((U-z+y,y)\).
There are exactly \(D-m_z(U)\) pairs, regardless of how many
critical tuples contain them. Their contribution to
\(\sum_{B\in\G_0}\eta_B\) satisfies
\[
 \frac{(r-2)(D-m_z(U))}{H-s}
 \le\frac{(r-2)bs}{H-s}\le r-2\le\lambda_U-1 .
\]
Indeed \(D-\tau=bs\), \(H-s=\tau+(b-1)s+r-2\ge bs\), and
\(\lambda_U\ge\alpha_0\tau\ge b\).
Summing over the possible images \(U\) gives
\[
 \sum_{B\in\G_0}\eta_B
 \le\sum_{\substack{U\in\G_1,\ z\in U\\m_z(U)\ge\tau}}(\lambda_U-1)
 \le\sum_{\substack{W\in\G\\z\in W}}(\lambda_W-1)_+ .
\]
Let \(I(u)\) and \(J(u)\) be the families of selected and marked
pivots, respectively. A pivot \(B\in\G_0\) can be marked only if
\(u\ge\theta_B\) and \(u>1-\eta_B\). The set of such \(u\) has
length at most \(\eta_B\). Hence
\begin{align*}
 \int_0^1 |J(u)|\,du
 &\le |\R_z|+\sum_{\substack{W\in\G\\z\in W}}\min\{1,\lambda_W\}
             +\sum_{B\in\G_0}\eta_B\\
 &\le |\R_z|+\sum_{\substack{W\in\G\\z\in W}}\lambda_W .
\end{align*}
Here the last inequality follows from
\(\min\{1,x\}+(x-1)_+=x\).
By construction \(I(u)\) and \(J(u)\) are disjoint, and every
critical tuple meeting \(I(u)\) meets \(J(u)\). Hence
\(|I(u)|\le |J(u)|\). Since
\(\int_0^1 |I(u)|\,du=\sum_{F\in\G,\,z\notin F}\theta_F\),
this proves \eqref{one}.

Finally, by \eqref{double} and \eqref{one}, the last sum in
\eqref{linear} is
\[
 \frac1b\sum_{z\in T'}
 \left(\sum_{\substack{W\in\G\\z\in W}}\lambda_W
       -\sum_{\substack{F\in\G\\z\notin F}}\theta_F\right)
 \ge -\frac1b\sum_{z\in T'}|\R_z|\ge-|\R|,
\]
where the weights in parentheses are those for the indicated \(z\).
This proves \eqref{needed}. Equality forces equality in \eqref{one}
for every \(z\). A positive \(\theta_F\) would give a nonempty
selection on an interval of positive length, making \eqref{one}
strict. With all \(\theta_F\) zero, equality forces all \(\lambda_W\)
to vanish as well. Since \(\alpha_0>0\), this proves
\eqref{gain-equality} in the remaining range.
\end{proof}

\begin{proof}[Proof of Theorems~\ref{cube} and~\ref{main}]
We return to the counterexample \(\D\) chosen in
Section~\ref{sec:rank}. By the minimality of \(m\), every family
\(\A\) obtained in Lemma~\ref{project} has weight at most \(B_p\).
Since \(w_{s+1}\ge w_s>0\), it follows from
Lemmas~\ref{project}, \ref{gain} and \ref{models} that
\begin{align*}
 B_m\le W_m(\D)
 &\le B_p+w_s\left(a_0-\sum_{j=1}^h c_ja_j-|\R|\right)\\
 &\le B_p+w_s(1-\gamma)_+a_0\\
 &\le B_p+w_s(1-\gamma)_+\binom ps=B_m .
\end{align*}
Thus all the inequalities are equalities. In particular, equality
holds in \eqref{needed}. If \(a_0=0\), then \(\R\) and all the
\(\G_j\) are empty, contrary to \(\PP\ne\varnothing\).

We claim that \(\G_0=\binom{[p]}s\). Fix \(z\in T'\) and let
\(F\in\G_0\). For any \(x\in F\) and \(y\in[p]\setminus F\),
\eqref{gain-equality} gives first \(F-x+z\in\G_1\) and then
\(F-x+y\in\G_0\). Since any two \(s\)-subsets of \([p]\) can be
obtained from one another by a sequence of such exchanges, the
claim follows. Note that this argument also applies when \(\gamma=1\).

In particular, \([s]\in\D\). Since \(\D\) is right-shifted, it
contains all \(s\)-subsets of \([m]\). If \(\D\) has a larger member,
then by downward closure it has an \((s+1)\)-set. Its complement has
size \(m-s-1\ge(r-1)s\), so we can choose \(r-1\) pairwise disjoint
\(s\)-sets in the complement, contrary to \eqref{adm}. Thus
\(\D\) consists of all sets of size at most \(s\), and
\(\widehat{\D}=\mathcal C_s([m])\), a contradiction. This proves
the bounds and the characterization of equality in both theorems.
The assertion on the maximizing indices follows from Lemma~\ref{models}.
\end{proof}

\section{Proofs of Theorems~\ref{band} and~\ref{containment}}
\label{sec:band}

Throughout this section, let \(r\ge3\) and \(t\ge1\) be fixed. We first
prove Theorem~\ref{containment}. The main point is that the same
constant \(\rho\) works in every dimension. This allows us to apply
the result to a growing set of coordinates in the proof of
Theorem~\ref{band}.

Denote by \(\mu_m\) the uniform probability measure on \(2^{[m]}\).
In the complement formulation \eqref{adm}, let \(Q\) denote the
largest measure of a model over all dimensions. Thus
\[
 \mathcal C_i(M)=\{A\subseteq[m]:|A\cap M|\le i\},
 \qquad |M|=t+ri,\qquad
 Q=\max_{i\ge0}2^{-t-ri}\sum_{j=0}^i\binom{t+ri}{j}.
\]
Since \(i/(t+ri)\to1/r<1/2\), the quantities in the maximum tend to
zero by the law of large numbers. Let \(m_0\) be the largest value
of \(t+ri\) for which the maximum is attained. We call a model of
measure \(Q\) \emph{optimal}. For \(m\ge m_0\), Theorem~\ref{cube}
implies that an admissible family has measure at most \(Q\), with
equality precisely for the optimal models.

\begin{lem}\label{gap}
There exists \(\rho=\rho(r,t)>0\) such that for every \(m\ge m_0\),
each admissible \(\D\subseteq 2^{[m]}\) of measure greater than
\(Q-\rho\) is contained in an optimal model.
\end{lem}

\begin{proof}
We first observe that if \(\D\) has even one member \(A\) outside a
model \(\mathcal C_i(M)\), then
\begin{equation}\label{deficit}
 \mu_m(\mathcal C_i(M)\setminus\D)\ge 2^{-|M|-1}.
\end{equation}
To see this, mark \(i+1\) points of \(A\cap M\) and choose \(r-1\)
pairwise disjoint \(i\)-subsets of \(M\) avoiding the marked points.
Extend each of these sets by a uniformly chosen subset of
\([m]\setminus M\), taking the first two such subsets to be
complementary. Together with \(A\), the resulting sets cover at least
\(m-|M|+ri+1=m-t+1\) points. Thus at least one of the \(r-1\) sets
is missing from \(\D\). If \(i>0\), their traces on \(M\) are distinct,
so the expected number of missing sets is at most
\(2^{|M|}\mu_m(\mathcal C_i(M)\setminus\D)\).
If \(i=0\), we may repeat the first set after the first two choices.
At least one of the first two sets is missing, and the same estimate
for these two sets has an extra factor of two. This proves
\eqref{deficit}.

Set \(b=r-1\). Choose \(N>m_0+r\) such that for every \(m>N\),
\[
 2^{r-1}\frac{r\sqrt m}{m-r+1}<2^{-m_0-3},
 \qquad
 \frac{t+b(s-1)}s\le 2^r-r-1\quad\text{if }m=t+rs.
\]
Such an \(N\) exists since \(2^r-r-1>b\). By Theorem~\ref{cube} and
finiteness, we can choose \(0<\rho<2^{-m_0-3}\) so that the lemma
holds for \(m_0\le m\le N\). Suppose to the contrary that the lemma
fails, and let \(m>N\) be the smallest such dimension. Among all
counterexamples in dimension \(m\), choose \(\D\) maximizing
\[
 \left(|\D|,\ \sum_{A\in\D}|A|,\ \sum_{A\in\D}\sum_{x\in A}x\right)
\]
in lexicographic order. Any admissible family containing \(\D\) is
also a counterexample. Hence \(\D\) is inclusion-maximal and is a
down-set. Since \(\rho<2^{-m_0-1}/3\), Lemma~\ref{reverse}(1)
implies that every right shift of \(\D\) is still a counterexample.
The last condition in our choice of \(\D\) implies that \(\D\) is
right-shifted.

We claim that no family \(\mathcal E\) with
\(\mu_m(\D\triangle\mathcal E)\le2^{-m_0-3}\) is contained in an
optimal model. Otherwise, if \(\mathcal E\subseteq\mathcal C\)
for such a model, then
\[
 \mu_m(\mathcal C\setminus\D)
 =Q-\mu_m(\D)+\mu_m(\D\setminus\mathcal C)
 <\rho+\mu_m(\D\triangle\mathcal E),
\]
contrary to \eqref{deficit} since \(\D\not\subseteq\mathcal C\).

We now estimate the influence of the last \(r\) coordinates.
For \(X\sim\mu_m\), let \(I_j\) be the probability that exactly one of
\(X\) and \(X\triangle\{j\}\) belongs to \(\D\).
Since \(\D\) is a down-set,
\[
 I_j=2\E\big[\mathbf 1_{\D}(X)(1-2\mathbf 1_{\{j\in X\}})\big].
\]
The sum of the \(m\) signs in parentheses has mean zero and variance
\(m\). Since \(\operatorname{Var}(\mathbf 1_{\D})\le1/4\), it follows
from the Cauchy--Schwarz inequality that \(\sum_j I_j\le\sqrt m\).
Moreover, \(\Pr(j\in X,\ X\in\D)\) is nondecreasing in \(j\) by
right shifting. Hence \(I_1\ge\cdots\ge I_m\). For
\(T=[m]\setminus[m-r]\), we obtain
\[
 \sum_{j\in T}I_j\le rI_{m-r+1}\le\frac{r\sqrt m}{m-r+1}.
\]

Let \(\PP\) be the family of pivots at \(m\) as in
Section~\ref{sec:rank}. If \(\PP=\varnothing\), deleting \(m\)
preserves the density of \(\D\), and any optimal model containing the
resulting family extends to one containing \(\D\). This contradicts
the minimality of \(m\).

Consider the exchange used in \eqref{exchange}, which deletes \(J\)
and adds \(F+m\) for each \(F\in I\). Since \(I,J\) are disjoint
subfamilies of \(\PP\), the proportion of sets changed is at most
\(|\PP|/2^m=I_m/2<2^{-m_0-3}\). By our claim, the resulting family
lies in no optimal model. Thus \(|I|\le |J|\) by the maximality of
\(|\D|\). Moreover, if \(I\ne\varnothing\) and each member of \(I\)
is at least as large as each member of \(J\), then \(|I|<|J|\).
Indeed, equality would increase the sum of the sizes of the members
of \(\D\). As in Lemma~\ref{rank}, every critical tuple meeting
the pivots of size greater than \((m-t)/r\) also meets those of size
less than \((m-t)/r\), and conversely. Applying the two inequalities
in opposite directions, we conclude that every pivot has size
\(s=(m-t)/r\).

For each \(R\subseteq T\), consider the family \(\A_R\) in the proof
of Lemma~\ref{project} and lift it to \([m]\) by adjoining the
coordinates of \(T\) freely. For a fixed \(X\subseteq[m-r]\), the
lift agrees with \(\D\) whenever the section \(\U_X\) is empty or
equals \(2^T\). For every other section, there is an edge of the cube
across which membership changes. There are \(2^{m-1}I_j\) such
edges in direction \(j\). Dividing by the number \(2^{m-r}\) of
sections, we see that the proportion of nonconstant sections is at
most \(2^{r-1}\sum_{j\in T}I_j<2^{-m_0-3}\). Again by our claim,
no lift is contained in an optimal model. Since \(m-r\ge m_0\), the
minimality of \(m\) implies \(\mu_{m-r}(\A_R)\le Q-\rho\) for every \(R\).

Applying \eqref{projection} with \(n=m\), we have \(w_s=1\) and
\(W_{m-r}(\A_R)=2^r|\A_R|\). Hence
\[
 |\D|\le 2^m(Q-\rho)+a_0-\sum_{j=1}^h
 \left(\sum_{\ell=j+1}^r\binom r\ell\right)a_j-|\R|.
\]
Here we only need \eqref{first} from the proof of Lemma~\ref{gain}.
Its proof uses the weak inequality \(|I|\le |J|\) established above
and \eqref{local}, which follows from right shifting and the common
size of the pivots. By our choice of \(N\), the coefficient of \(a_1\)
in \eqref{first} is \((t+b(s-1))/s\le 2^r-r-1\). For \(j\ge2\) the
coefficient of \(a_j\) is \(\binom{r-2}{j-1}\le\binom r{j+1}\).
Consequently, \(|\D|\le2^m(Q-\rho)\), a contradiction.
\end{proof}

\begin{proof}[Proof of Theorem~\ref{containment}]
Let \(\rho\) be as in Lemma~\ref{gap}, decreasing it if necessary
so that \(\rho\le2^{-2m_0}\). If \(n\ge m_0\), then
\(m(n,r,t)=2^nQ\), and the lemma applied to the complements gives
the desired containment. If \(t\le n<m_0\), then \(\rho 2^n<1\), so
\(\F\) itself is extremal.

It remains to prove uniqueness. By Theorem~\ref{cube} and the
choice of \(m_0\), membership in any extremal family is determined
by at most \(m_0\) coordinates. Let \(\mathcal B\) and \(\mathcal B'\)
be two distinct extremal families. Since they have the same size,
\(\mathcal B\setminus\mathcal B'\ne\varnothing\). All sets agreeing
with any one member of this difference on the union of the two
blocks also belong to the difference. Hence its measure is at least
\(2^{-2m_0}\), and \(\mathcal B\cap\mathcal B'\) cannot contain \(\F\).
\end{proof}

In the proof of Theorem~\ref{band} we need the following estimate
even when the density \(\alpha\) is arbitrarily small. Let
\(\mathcal H\subseteq\binom{[N]}a\) have density \(\alpha>0\), where
\(a\ge1\). Then for \(0\le l\le a\),
\begin{equation}\label{bandshadow}
 \frac{|\{L\in\binom{[N]}l:L\subseteq A\text{ for some }A\in\mathcal H\}|}
      {\binom Nl}\ge\alpha^{l/a}.
\end{equation}
Choose a member of \(\mathcal H\) uniformly at random and list its elements in a
uniformly random order \(X_1,\ldots,X_a\). Let
\[
 u_j=\log(N-j+1)-H(X_j\mid X_1,\ldots,X_{j-1}),
\]
where we use natural logarithms in the definition of entropy.
We claim that \(u_{j+1}\ge u_j\) for \(j<a\). Fix the first
\(j-1\) elements. The next two elements are distinct and have a
common distribution \(p\) on the remaining \(M=N-j+1\) points.
By the log-sum inequality, their mutual information is at least
\[
 -\log\left(1-\sum_i p_i^2\right)\ge\log\frac M{M-1},
\]
since their joint distribution assigns mass one to the off-diagonal,
whereas \(p\otimes p\) assigns it mass \(1-\sum_i p_i^2\).
Averaging over the first \(j-1\) elements gives the claim by
exchangeability. By the chain rule, \(\sum_{j=1}^a u_j=-\log\alpha\).
Thus the first \(l\) terms sum to at most \(-(l/a)\log\alpha\).
On the other hand, \(H(X_1,\ldots,X_l)\) is at most the logarithm
of the number of ordered \(l\)-sets in the shadow of \(\mathcal H\).
Combining these inequalities gives \eqref{bandshadow}.

\begin{proof}[Proof of Theorem~\ref{band}]
Suppose to the contrary that the theorem fails. By
Theorem~\ref{main}, we can choose a sequence of counterexamples
with \(k/n\to1/2\) from above and \(n\to\infty\), since there are only
finitely many ratios for bounded \(n\). For each counterexample,
choose a family of maximum size which is not of the form
\(\B_i^{(k)}(M)\). Take complements
and apply right shifts until we obtain a right-shifted family
\(\D\subseteq\binom{[n]}d\), where \(d=n-k\). Let \(\nu\) denote the
uniform probability measure on this layer.

We first show that all but a vanishing proportion of the members
of \(\D\) belong to a single model on a bounded number of coordinates.
Choose \(l=l(n)\to\infty\) so slowly that
\(l^2/n+l|k/n-1/2|\to0\). For \(Y\sim\nu\), the distribution of
\(Y\cap[l]\) differs from \(\mu_l\) by \(o(1)\) in total variation.
Indeed, if we sample with replacement, the probability of a
repeated point is at most \(\binom l2/n\). Changing the success probability from
\(d/n\) to \(1/2\) gives an additional error of at most
\(l|d/n-1/2|\). Furthermore, with probability \(1-o(1)\),
\begin{equation}\label{bandprefix}
 |Y\cap[j]|\ge j/r\qquad(l<j\le n).
\end{equation}
Since \(d/n-1/r\) is bounded away from zero, Hoeffding's inequality
for sampling without replacement \cite{Hoeff} bounds the probability
of failure at \(j\) by \(e^{-cj}\) for some \(c>0\). Summing over
\(j>l\) gives \eqref{bandprefix} with the stated probability.

Let \(\mathcal T\) be the family of traces on \([l]\) of the members
of \(\D\) satisfying \eqref{bandprefix}. For any \(r\) such members,
the index \(j\) in \eqref{prefix} must satisfy \(j\le l\). Otherwise
the sum in \eqref{prefix} is at least \(j\). Hence their traces cover
at most \((j-t)+(l-j)=l-t\) points, and \(\mathcal T\) is admissible.
Since \(k,d\to\infty\), any fixed optimal cube model restricts to a
nonempty family on the layer for large \(n\). The same estimate on total
variation gives density \(Q+o(1)\) for this family. Hence
\[
 \mu_l(\mathcal T)\ge\nu(\D)-o(1)\ge Q-o(1).
\]
By Lemma~\ref{gap}, all members of \(\mathcal T\) belong to an optimal
model on a block \(M\subseteq[l]\) of size \(m'=t+ri\le m_0\). Let
\(\mathcal C=\{Y\in\binom{[n]}d:|Y\cap M|\le i\}\).
Then \(\nu(\D\setminus\mathcal C)=o(1)\).

We next show that \(\D\subseteq\mathcal C\). Otherwise, passing to a
subsequence, we may assume \(\D\setminus\mathcal C\ne\varnothing\).
Among all \(E\subseteq M\) of size at least \(i+1\), choose one
maximizing \(\alpha=\Pr(Y\in\D\mid Y\cap M=E)\). Each trace on \(M\)
has probability at least \(2^{-m_0-1}\) for large \(n\) by the estimate
on total variation. Hence
\[
 0<\alpha=o(1),\qquad \nu(\D\setminus\mathcal C)\le\alpha.
\]
As in the proof of \eqref{deficit}, mark \(i+1\) points of \(E\)
and choose pairwise disjoint \(i\)-sets \(E_1,\ldots,E_{r-1}\) in \(M\)
avoiding these points. This time the sets outside \(M\) must have
prescribed sizes. Let \(N=n-m'\) and take a uniformly random ordering
of the \(N\) points outside \(M\). Let \(Y_1,\ldots,Y_{r-1}\) be consecutive
blocks of length \(d-i\) in this ordering, continuing cyclically.
Each \(Y_j\) is a uniform \((d-i)\)-set, and the set of points left
uncovered is uniform of size
\[
 l'=\max\{0,N-(r-1)(d-i)\}=o(N)
\]
since \(r\ge3\) and \(d/N\to1/2\).

The sets obtained by deleting \(E\) from the members of \(\D\) with
trace \(E\) form a family of \(a\)-sets of density \(\alpha\), where
\(a=d-|E|\sim N/2\). By \eqref{bandshadow}, the probability that the
uncovered set lies in one of these \(a\)-sets is at least
\(\alpha^{l'/a}\ge\sqrt\alpha\) for large \(n\), since \(l'/a\to0\).
In this event, if all \(E_j\cup Y_j\) belong to \(\D\), then together
with the corresponding member of trace \(E\) they cover all \(N\)
points outside \(M\) and at least \(ri+1\) points of \(M\), a
contradiction. Thus for some \(j\), the probability that
\(E_j\cup Y_j\notin\D\) is at least \(\sqrt\alpha/(r-1)\).
Consequently, for large \(n\),
\[
 \nu(\mathcal C\setminus\D)
 \ge 2^{-m_0-1}\frac{\sqrt\alpha}{r-1}
 >\alpha\ge\nu(\D\setminus\mathcal C).
\]
It follows that \(|\mathcal C|>|\D|\), contrary to the choice of a
maximum family. Hence \(\D\subseteq\mathcal C\), and equality follows
from the admissibility of \(\mathcal C\).

Finally, since \(d/n\to1/2\) and \(m'\) is bounded, \(rd\ge n\) and
\(k>t+(r-1)i\) for large \(n\). Thus Lemma~\ref{reverse}(2)
allows us to reverse each shift without changing the model index.
Taking complements, we conclude that the original family is of
the form \(\B_i^{(k)}(M')\) for some \((t+ri)\)-set \(M'\), a
contradiction.
\end{proof}

\section{Proof of Theorem~\ref{all}}\label{sec:large}

As before, let \(d=n-k\). We wish to show that if the complement
family has at least \(\binom{n-t}{d}\) members, then there are \(t\)
points which belong to none of them. To see the connection with
perfect matchings, consider first the case \(rd=n\) and \(t=1\).
In this case, \(r\) sets of size \(d\) cover \([n]\) if and only if
they form a partition of \([n]\). We shall use a similar argument
when \(rd\) is close to \(n\). For the other values of \(d\) we use
Lemma~\ref{prefixlem} and a counting argument.

\begin{proof}
Let \(r\ge180t\) and \(t\le k\le(r-1)n/r\). Then \(rd\ge n\).
Suppose that an \(r\)-wise \(t\)-intersecting family of \(k\)-sets
has at least \(\binom{n-t}{k-t}=\binom{n-t}{d}\) members. If \(k=t\),
then all members coincide. If \(d=1\), then \(r\ge n\), and so
all members have at least \(t\) common points. In either case
the result follows. Hence we may assume that \(k>t\) and \(d\ge2\).

By reversing the order in the shifting argument of
Section~\ref{sec:rank}, we may apply left shifts to the family of
complements. Denote the resulting left-shifted family by \(\D\)
and let \(\F=\{[n]\setminus D:D\in\D\}\). Note that the union of
any \(r\) members of \(\D\) has size at most \(n-t\). We distinguish
two cases.

\smallskip
\noindent\textbf{Case 1.} \(d/n\le6/(5r)\).

Put \(N=n-t+1\). We shall show that \(\D=\binom{[N-1]}d\).
In view of the lower bound on \(|\D|\) and the fact that \(\D\) is
left-shifted, it suffices to show that no member of \(\D\) has
largest element \(N\).

Let \(A\) be a uniformly chosen \(d\)-subset of \([n]\) and put
\[
 \beta=\Pr(A\in\D\mid\max A=N),\qquad
 x=\Pr(A\notin\D\mid\max A<N),\qquad P=\Pr(\max A\ge N).
\]
Observe that \(\Pr(A\in\D\mid\max A=j)\) is nonincreasing in \(j\).
Indeed, given a uniform \((d-1)\)-subset of \([j-1]\), with probability
\((d-1)/j\) replace a uniformly chosen element by \(j\). The resulting
set is uniform on \(\binom{[j]}{d-1}\). Adjoining \(j\) to the original
set and \(j+1\) to the resulting set gives the assertion by left shifting.
Consequently,
\[
 1-P\le\Pr(A\in\D)\le (1-P)(1-x)+P\beta .
\]
Since each of the last \(t\) points belongs to \(A\) with probability
\(d/n\), we have
\[
 P\le\frac{td}{n}\le\frac1{150},\qquad
 (1-P)x\le P\beta,\qquad x\le\frac{\beta}{149}.
\]
It remains to exclude the possibility that \(\beta>0\).

Suppose to the contrary that \(\beta>0\). To obtain a ground set of
size \(rd\), insert \(rd-N\) new points before the points of \([N]\).
Call a \(d\)-subset of this enlarged set an \emph{allowed block} if
its intersection with \([N]\) is contained in some member of
\(\D\cap\binom{[N]}d\). The family of allowed blocks is left-shifted.
Indeed, a left shift within \([N]\) is permitted by the left shifting
of \(\D\), and replacing an old point by a new one only reduces the
intersection with \([N]\). A partition into \(r\) allowed blocks would
give \(r\) members of \(\D\) covering \([N]\), a contradiction.

Let \(y\) be the proportion of missing blocks and let \(\alpha\) be
the proportion of blocks through \(N\) that are allowed. By left
shifting, this proportion is smallest at \(N\). We claim that
\[
 y\le\frac1{150},\qquad \alpha\ge\beta,\qquad y\le\frac1r+x .
\]
Choose a block uniformly at random and complete its intersection with
\([N]\) to a \(d\)-set of \([N]\) uniformly at random. By symmetry,
the resulting set is uniform on \(\binom{[N]}d\). The proportion of
sets missing from \(\D\) on this layer is at most \(P\), by monotonicity
in the largest element. If the completion belongs to \(\D\), the block
is allowed. This proves the first inequality. For a random block
through \(N\), the same procedure gives a uniform \(d\)-set with
largest element \(N\), proving the second inequality. For a block
avoiding \(N\), complete its intersection with \([N-1]\) within
\([N-1]\). Hence the proportion of missing blocks among those avoiding
\(N\) is at most \(x\). Since a random block contains \(N\) with
probability \(1/r\), the third inequality follows.

As there is no partition into allowed blocks, Lemma~\ref{matching}
in Appendix~A gives
\[
 \frac{\beta}{64}\le\frac{\alpha}{64}<y
 \le\frac1r+\frac{\beta}{149},
 \qquad\text{and hence}\qquad
 \beta<\frac{64\cdot149}{85r}<\frac{113}{r}.
\]
We now choose an allowed block through \(N\) so that the remaining
points can be partitioned into \(r-1\) allowed blocks. To this end,
first choose a block through \(N\) uniformly at random, and let \(Z\)
be the proportion of missing blocks among those disjoint from it.
By the bound on the missing blocks avoiding \(N\) and by \eqref{var}
applied to sets of sizes \(d\) and \(d-1\) on \(rd-1\) points, we have
\[
 \E Z\le x,\qquad
 \operatorname{Var}(Z)\le
 \frac{d(d-1)x}{((r-1)d-1)(r-1)d}\le\frac{x}{(r-1)^2}.
\]
The chosen block is allowed with probability \(\alpha\). Thus, by
the Cauchy--Schwarz inequality, the conditional expectation of \(Z\)
given that the block is allowed is at most
\[
 x+\frac{\sqrt{x/\alpha}}{r-1}
 \le\frac{113/149+1/\sqrt{149}}{r-1}
 <\frac1{r-1}.
\]
Fix an allowed block for which \(Z<1/(r-1)\). In a uniformly random
partition of its complement into \(r-1\) blocks, the expected number
of missing blocks is \((r-1)Z<1\). Hence there is a partition in
which all blocks are allowed. Together with the fixed block, this
gives the desired contradiction.

\smallskip
\noindent\textbf{Case 2.} \(d/n>6/(5r)\).

If all members of \(\F\) have \(t\) common points, then the lower
bound on \(|\F|\) implies that \(\F\) is a full \(t\)-star.
Suppose otherwise. Put
\[
 s=12t,\qquad h=r-s,\qquad m=t+s=13t.
\]
We first show that \(\F\) is \(h\)-wise \(m\)-intersecting. Suppose
that \(h\) members have fewer than \(m\) points in common. As long as
their intersection contains at least \(t\) points, some member
of \(\F\) misses a point of this intersection. Adding such a member
decreases the size of the intersection by at least one. After at
most \(s\) additions we obtain at most \(r\) members having fewer
than \(t\) common points, a contradiction. In particular, \(k\ge m\).

Reverse the order of the ground set so that \(\D\) is right-shifted.
For a \(d\)-set \(A\), consider the walk
\[
 X_j=j-h|A\cap[j]|,\qquad 0\le j\le n,
\]
where \([0]=\varnothing\). If \(A\in\D\), applying Lemma~\ref{prefixlem}
to \(h\) copies of \(A\) gives \(X_j\ge m\) for some \(j\).
Since each upward step has size one, the walk must visit each of
the levels \(1,\ldots,m\).

We claim that for a uniformly chosen \(d\)-set \(A\), the probability
that the walk reaches level one is at most
\begin{equation}\label{eq:large-first-hit}
 \frac{hk}{(h-1)n}.
\end{equation}
We may assume that \(L=hd-n>0\), since otherwise the bound is at
least one. To avoid level one we must have \(1\in A\). Conditional
on \(1\in A\), write \(A=\{1=a_1<a_2<\cdots<a_d\}\), put
\(a_{d+1}=n+1\) and let \(G_i=a_{i+1}-a_i\). Then
\((G_1,\ldots,G_d)\) is a uniform composition of \(n\) into \(d\)
positive parts.

For a fixed composition, consider the \(d\) cyclic shifts of the
sequence \(h-G_1,\ldots,h-G_d\), counted by their starting positions.
At least \(L/(h-1)\) of them have all partial sums strictly positive.
Indeed, let \(S_0=0\), let \(S_j\) be the \(j\)th partial sum and
extend the sequence to all integer indices by \(S_{j+d}=S_j+L\).
For each integer \(z\), let \(j(z)\) be the last index for which
\(S_{j(z)}\le z\). Starting immediately after \(j(z)\) gives positive
partial sums. Since \(j(z+L)=j(z)+d\), we may count \(z\) modulo \(L\)
and the starting positions modulo \(d\). Each position accounts for
at most \(h-1\) values of \(z\), as \(j(z)=j\) implies
\(S_j\le z<S_{j+1}\) and \(S_{j+1}-S_j\le h-1\).

In the corresponding order, \(a_{b+1}=1+\sum_{i=1}^b G_i\le 1+hb\)
for \(0\le b\le d\). If \(|A\cap[j]|=b\), then \(j<a_{b+1}\), so
\(X_j\le0\). By cyclic symmetry, the probability of avoiding level
one is therefore at least
\[
 \frac dn\cdot\frac{L}{(h-1)d}
 =1-\frac{hk}{(h-1)n},
\]
which proves \eqref{eq:large-first-hit}.

To apply this estimate successively, expose the walk up to its first
visit to level \(j\), where \(0\le j<m\). If we have exposed \(b\)
points of \(A\), then we have also exposed \(j+(h-1)b\) points
outside \(A\). Given this initial segment, the remaining \(d-b\)
points of \(A\) form a uniform subset of the remaining \(n-j-hb\)
points. This follows since the first visit is determined by the
initial segment alone. Note that
\(h(d-b)-(n-j-hb)=hd-n+j\). If \(n-j-hb>0\) and \(hd\ge n-j\),
then
\[
 \frac{k-j-(h-1)b}{n-j-hb}\le\frac{k-j}{n-j}.
\]
By \eqref{eq:large-first-hit}, the conditional probability of
reaching level \(j+1\) is at most \(h(k-j)/((h-1)(n-j))\).
This is also true if \(hd<n-j\), since then the bound exceeds one,
or if no points remain, since then the probability is zero.
Multiplying these bounds for \(0\le j<m\), and writing
\((a)_i=a(a-1)\cdots(a-i+1)\), we obtain
\begin{align*}
 \frac{|\D|}{\binom{n-t}{d}}
 &\le \frac{\binom nd}{\binom{n-t}d}
       \left(\frac h{h-1}\right)^m\frac{(k)_m}{(n)_m}
 =\left(\frac h{h-1}\right)^{13t}
       \frac{(k-t)_{12t}}{(n-t)_{12t}}\\
 &\le \exp\left(\frac{13t}{h-1}-\frac{72t}{5r}\right)<1 .
\end{align*}
Here we used the fact that each factor in the last factorial ratio
is at most \(k/n=1-d/n<1-6/(5r)\) and that
\(h-1\ge(167/180)r\). This contradicts the lower bound on \(|\D|\).

In both cases the shifted family \(\D\) is a model of index zero.
Since \(rd\ge n\) and \(k>t\), we may apply Lemma~\ref{reverse}(2)
to undo the shifts one at a time. Taking complements, we conclude
that the original family is a full \(t\)-star.
\end{proof}

\appendix
\section{Perfect matchings in shifted families}

Iarovikova et al.\ \cite[Proposition~57]{IKKN} proved that a
sufficiently dense shifted family contains a partition, provided
that the number of blocks is sufficiently large and the relative
minimum degree is bounded below by a positive constant. In
Section~\ref{sec:large} the relative minimum degree may tend to
zero with the proportion of missing sets. For this reason we need
the following result.

\begin{lem}\label{matching}
Let \(\ell,u\) be positive integers and let
\(\mathcal L\subseteq\binom{[\ell u]}u\) be left-shifted. Let
\(h\) be the proportion of missing sets and let \(\alpha\) be the
minimum, over all points \(i\), of the proportion of \(u\)-sets
containing \(i\) that belong to \(\mathcal L\). If
\[
 h\le\frac1{150}\qquad\text{and}\qquad 64h\le\alpha,
\]
then \(\mathcal L\) contains a partition of \([\ell u]\).
\end{lem}

\begin{proof}
Suppose to the contrary that every partition of \([\ell u]\)
into \(\ell\) blocks of size \(u\) contains a block missing from
\(\mathcal L\). Since the expected number of missing blocks in a
random partition is \(\ell h\), we have \(h\ge1/\ell\) and hence
\(\ell\ge150\). If \(u=1\), then \(\alpha>0\) implies that every
singleton belongs to \(\mathcal L\). Thus we may assume \(u\ge2\).

We delete the points of a member of \(\mathcal L\) and consider
the induced family on the remaining points in their original order.
This family is again left-shifted. Moreover, a partition of the
remaining points by its members, together with the deleted block,
would give the desired partition. Hence \(h\ge1/\ell\) holds at each
step, where we use \(\ell,h,\alpha\) for the current parameters.
We shall choose the blocks successively so that
\begin{equation}\label{inv}
 h\le0.0088,\qquad 64h\le\alpha .
\end{equation}
Once \(\ell=112\), this contradicts \(h\ge1/112\).

To estimate the proportion of missing sets after a deletion,
we first prove a variance bound. All averages on a layer are uniform.
Let \(a,b\) be positive integers with \(a+b\le M\). For a function
\(f\) on the \(a\)-sets of \([M]\) and a \(b\)-set \(B\), put
\[
 (Tf)(B)=\E[f(A)\mid A\cap B=\varnothing].
\]
We claim that
\begin{equation}\label{var}
 \operatorname{Var}(Tf)\le
 \frac{ab}{(M-a)(M-b)}\operatorname{Var}(f).
\end{equation}
On each layer let \(U_j\) be the span of the indicators
\(e_S(A)=\mathbf1_{\{S\subseteq A\}}\) with \(|S|\le j\). We write
\((a)_j\) for the falling factorial, with \((a)_0=1\) and
\((a)_j=0\) for nonnegative integers \(a<j\). For \(|S|=j\le a\),
inclusion--exclusion gives
\[
 Te_S(B)=\frac{(a)_j}{(M-b)_j}
          \sum_{S'\subseteq S}(-1)^{|S'|}e_{S'}(B).
\]
Since a uniform disjoint pair has uniform marginals, the same
formula holds for the adjoint \(T^*\) with \(a\) and \(b\)
interchanged. Only the term with \(S'=S\) can have degree \(j\).
Hence \(T^*T\) preserves \(U_j\) and acts on \(U_j\) modulo
\(U_{j-1}\) by the scalar
\[
 \frac{(a)_j(b)_j}{(M-a)_j(M-b)_j}
 \qquad (1\le j\le\min(a,b)).
\]
If \(j>b\), the image of \(T\) lies in \(U_{j-1}\) on the layer of
\(b\)-sets, so the scalar is zero. By self-adjointness these are
also the scalars on \(U_j\ominus U_{j-1}\). Since \(a+b\le M\),
each successive factor is at most one. Thus the largest scalar
on the orthogonal complement of the constants is at most the one
for \(j=1\). As \(U_a\) contains all functions on the \(a\)-sets,
this proves \eqref{var}.

We now take \(M=\ell u\) and \(a=b=u\). Let \(f\) be the indicator
of the missing \(u\)-sets and \(L\) the orthogonal projection of
\(f-h\) onto \(U_1\ominus U_0\). The above calculation for \(T\)
itself gives the eigenvalues \((-1)^j(u)_j/(M-u)_j\). For \(j=1\)
this is \(-1/(\ell-1)\), and for \(j\ge2\) its absolute value is at
most \(1/(\ell-1)^2\). Since \(\|f-h\|_2^2\le h\), we have
\begin{equation}\label{linearT}
 Tf=h-\frac{L}{\ell-1}+R,\qquad
 \E R=0,\qquad \|R\|_2\le\frac{\sqrt h}{(\ell-1)^2}.
\end{equation}

Let \(d_i=\E[f(A)\mid i\in A]\) be the missing degree of \(i\) and put
\(\Delta=\max_i d_i=1-\alpha\). We compare sets coordinatewise,
listing their elements in increasing order. By left shifting,
\(f\) is increasing and \(d_1\le\cdots\le d_{\ell u}\). Thus the
largest remaining point always has maximum missing degree.

Denote the two largest points by \(v=\ell u\) and \(w=v-1\).
We use primes for the parameters after deleting a trial block.
If we delete a uniformly chosen block containing \(v\) but not
\(w\), the expected missing degree of \(w\) is
\[
 e=\E[f(A)\mid w\in A,\ v\notin A]\le d_w\le\Delta .
\]
Indeed, replacing a random point of \(A\setminus\{w\}\) by \(v\)
gives a uniform set containing both points and can only increase \(f\).
For \(a=u,b=u-1\) on \(\ell u-1\) points and \(a=b=u-1\) on
\(\ell u-2\) points, the factors in \eqref{var} are, respectively,
\[
 \frac{u-1}{(\ell-1)((\ell-1)u-1)}
 \quad\text{and}\quad
 \left(\frac{u-1}{(\ell-1)u-1}\right)^2.
\]
Both are at most \(1/(\ell-1)^2\). In applying \eqref{var} we
first choose a uniform block subject only to the specified point
conditions. We require the block to belong to \(\mathcal L\) only
after estimating the moments.

Suppose that \(\ell>112\) and \eqref{inv} holds. We distinguish
two cases according to \(\Delta\).

\smallskip
\noindent\textbf{Case 1.} \(\Delta\ge1/5\).

We choose a block containing \(v\) uniformly at random and delete it. The expected value
of \(h'\) equals the proportion of missing sets avoiding \(v\).
Applying \eqref{var} to these sets and the remaining \(u-1\) points
of the deleted block gives
\[
 \E h'=h-\frac{\Delta-h}{\ell-1},\qquad
 \operatorname{Var}(h')\le\frac{h}{(\ell-1)^2}.
\]
If \(w\) survives, then \(\Delta'\) is the missing degree of \(w\).
Under this condition it has mean \(e\) and variance at most
\(e(1-e)/(\ell-1)^2\), by \eqref{var} with \(a=b=u-1\) on
\(\ell u-2\) points. Put \(x=(\ell-1)(\Delta-e)\). Since
\(1-e=\alpha+x/(\ell-1)\), Chebyshev's inequality yields
\begin{align*}
 \Pr\left(\Delta'>\Delta+\frac2{\ell-1}
                    \,\middle|\,w\text{ survives}\right)
 &\le \frac{\alpha+x/(\ell-1)}{(2+x)^2}\\
 &\le\frac{\alpha}{4}+\frac1{8(\ell-1)} .
\end{align*}
The chosen block belongs to \(\mathcal L\) with probability
\(\alpha\) and contains \(w\) with probability at most \(1/\ell\).
Since \(\alpha\ge64h\ge64/\ell\), the probability that the block
belongs to \(\mathcal L\), \(w\) survives and
\(\Delta'\le\Delta+2/(\ell-1)\) is at least
\[
 \frac34\alpha-\frac1\ell-\frac1{8(\ell-1)}
 \ge0.73\alpha.
\]
By the Cauchy--Schwarz inequality, the conditional mean of \(h'\)
on this event is at most
\[
 h-\frac{\Delta-h-\sqrt{h/(0.73\alpha)}}{\ell-1}
 \le h-\frac{2}{64(\ell-1)} .
\]
Here we used \(1/5-0.0088-1/\sqrt{0.73\cdot64}>2/64\).
Thus we can choose such a block with \(64h'\le64h-2/(\ell-1)\).
Since \(\alpha'\ge\alpha-2/(\ell-1)\), both inequalities
in \eqref{inv} still hold.

\smallskip
\noindent\textbf{Case 2.} \(\Delta<1/5\).

Let \(A\) be a block chosen uniformly at random. We shall show that for some
\(A\in\mathcal L\) we have \(\Delta'\le0.42\) and
\begin{equation}\label{smallincrement}
 h'\le h+\frac{14}{(\ell-1)^3}+
              \frac{1.52\sqrt h}{(\ell-1)^2}.
\end{equation}
Note that \(h'=Tf(A)\). In view of the negative coefficient
of \(L\) in \eqref{linearT}, we give more weight to the members
of \(\mathcal L\) for which \(L\) is positive.

Let \(p=1/\ell\), \(\pi_j=(u)_j/(\ell u)_j\) for \(j\le4\), and
\(\sigma^2=\E L^2\le h\). Recall that \(M=\ell u\). Since
\(f-h-L\) is orthogonal to each point indicator, we have
\[
 L(A)=\sum_{i\in A}c_i,\qquad
 c_i=\frac{M-1}{M-u}(d_i-h),\qquad \sum_i c_i=0 .
\]
Indeed, given \(i\in A\), the above sum has mean
\(c_i(M-u)/(M-1)=d_i-h\). In particular,
\(\max_i|c_i|\le1/(5(1-p))\).
Let \(s_j=\sum_i c_i^j\). Expanding the second and fourth moments
and grouping the terms according to the multiplicities of the
indices, we obtain
\begin{align*}
 \sigma^2&=(p-\pi_2)s_2\ge p(1-p)s_2,\\
 \E L^4&=(p-7\pi_2+12\pi_3-6\pi_4)s_4
          +3(\pi_2-2\pi_3+\pi_4)s_2^2.
\end{align*}
Since \(\sum_i c_i=0\), the sums over ordered tuples of distinct indices
for the patterns \(31\), \(22\), \(211\) and \(1111\) are, respectively,
\[
 -s_4,\qquad s_2^2-s_4,\qquad 2s_4-s_2^2,\qquad 3s_2^2-6s_4.
\]
Using \(\pi_{j+1}\le p\pi_j\) and \(p\le1/113\), we have
\[
 \E L^4\le p s_4+3p^2s_2^2
 \le\left(\frac{0.04}{(1-p)^3}+\frac{3h}{(1-p)^2}\right)\sigma^2
 \le0.069\sigma^2 .
\]
Since \(\E L=0\) and
\((\E L^2)^3\le(\E|L|)^2\E L^4\), it follows that
\[
 m_L:=\E L_+=\E L_-\ge\frac{\sigma^2}{2\sqrt{0.069}},
 \qquad L_\pm=\max\{\pm L,0\}.
\]

We next estimate the contribution of the missing sets. Recall
that two increasing functions on a uniform layer have nonnegative
covariance in the coordinatewise order defined above. To see this,
condition on whether the largest point belongs to the set. By
induction on the number of points, both conditional covariances are
nonnegative, the assertion being trivial for a layer consisting of
one set. Replacing a random element by the largest point shows that
both conditional means are at least as large when this point is
present. The assertion now follows by the law of total covariance.

Since the \(c_i\) are nondecreasing, \(L\) is increasing. Applying
the preceding observation to \(f\) and \(-L_-\), we obtain
\(\E[fL_-]\le h m_L\). Moreover, \(\E[fL]=\sigma^2\) by
orthogonality. Thus, for \(W_0=(1-f)(1+2\mathbf1_{\{L>0\}})\),
\[
 \E[W_0 L]
 =2m_L-3\sigma^2-2\E[fL_-]
 \ge2(1-h)m_L-3\sigma^2
 \ge0.75\sigma^2 .
\]

It remains to exclude the blocks for which \(\Delta'>0.42\).
Denote this event by \(J\). If \(v\) survives, its missing degree
has conditional mean \(\Delta\) and variance at most
\(0.16/(\ell-1)^2\), by \eqref{var} with \(a=u-1,b=u\) on
\(\ell u-1\) points. If \(v\) is deleted and \(w\) survives, the
mean at \(w\) is \(e\le\Delta\), with the same variance bound
since \(\Delta<1/5\). In either case the point in question attains
\(\Delta'\). The probability that both points are deleted is at
most \(\ell^{-2}\). Hence, by Chebyshev's inequality applied
conditionally in each of the first two cases,
\[
 \Pr(J)\le\ell^{-2}+\frac{0.16}{0.22^2(\ell-1)^2}
          \le\frac{4.4}{(\ell-1)^2}.
\]
Let \(W=W_0\mathbf1_{J^c}\). Since \(W\ge1-f-\mathbf1_J\) and
\(0\le W\le3\), we have \(\E W\ge1-h-\Pr(J)\ge0.99\) and
\(\operatorname{Var}(W)\le9/4\). By the Cauchy--Schwarz inequality,
\(\E[W_0L\mathbf1_J]\le3\sigma\sqrt{\Pr(J)}\). Completing the square gives
\[
 \E[WL]\ge0.75\sigma^2-\frac{3\sqrt{4.4}\,\sigma}{\ell-1}
         \ge-\frac{13.2}{(\ell-1)^2}.
\]
By \eqref{linearT}, \(\E[WR]\le1.5\sqrt h/(\ell-1)^2\), as
\(\E R=0\). Consequently,
\[
 \frac{\E[Wh']}{\E W}
 \le h+\frac1{0.99}
       \left(\frac{13.2}{(\ell-1)^3}
             +\frac{1.5\sqrt h}{(\ell-1)^2}\right).
\]
Thus some block of positive weight satisfies \eqref{smallincrement}.
By the choice of \(W\), this block belongs to \(\mathcal L\) and
satisfies \(\Delta'\le0.42\).

We now complete the proof. Only in Case~2 can \(h\) increase.
Since \(1.52\sqrt{0.0088}<0.143\), summing \eqref{smallincrement}
over these steps gives
\[
 h\le\frac1{150}+
 \sum_{j=112}^{\infty}\left(\frac{14}{j^3}+\frac{0.143}{j^2}\right)
 \le\frac1{150}+\frac7{111^2}+\frac{0.143}{111}<0.0088.
\]
Here we bounded the sum by the integral from \(111\) to infinity.
The bound includes the first step at which \eqref{inv} could fail,
since the increment depends only on the value of \(h\) before
deletion. In Case~2 we also have
\(\alpha'\ge0.58>64\cdot0.0088\), and Case~1 preserves
both inequalities in \eqref{inv}. Hence we can continue until
\(\ell=112\), contradicting \(h\ge1/112\).
\end{proof}

\subsection*{Acknowledgements}
Yulai Ma was partially supported by the National Natural Science Foundation of China (No. 12601673, 12631013). Generative AI tools were used to assist in developing proof strategies, deriving
and checking parts of the arguments, and revising this manuscript. The author checked all mathematical arguments and results, and takes full responsibility
for the content of the paper.

\end{document}